\documentclass[reqno,11pt]{amsart}
\usepackage[T1]{fontenc}
\usepackage[utf8]{inputenc}
\usepackage{lmodern,amsmath,amssymb,amsthm,mathtools,mathrsfs}
\usepackage{enumitem,booktabs,tabularx,array,microtype,xcolor,hyperref}
\usepackage{tikz,placeins,needspace}
\usetikzlibrary{arrows.meta,positioning,calc}
\hypersetup{pdftitle={Uniqueness of radial bound states for general nonlinearities},colorlinks=true,linkcolor=blue!60!black,citecolor=blue!60!black,urlcolor=blue!60!black}
\allowdisplaybreaks[2]
\setlist[enumerate]{itemsep=3pt,topsep=5pt}
\newtheorem{lemma}{Lemma}[section]
\newtheorem{proposition}[lemma]{Proposition}
\newtheorem{corollary}[lemma]{Corollary}
\newtheorem{maintheorem}{Theorem}

\newtheorem*{blconjecture}{Berestycki--Lions uniqueness conjecture}
\theoremstyle{definition}

\theoremstyle{remark}

\numberwithin{equation}{section}
\newcommand{\R}{\mathbb R}

\newcommand{\rev}[1]{{\color{red}\hypersetup{citecolor=red,linkcolor=red,urlcolor=red}#1}}

\title[Uniqueness of radial bound states]{Uniqueness of radial bound states for elliptic equations with general nonlinearities}

\author[Kai Yang]{Kai Yang}
\address[Kai Yang]{School of Mathematics, Southeast University,
Nanjing 211189,  China }
\email{kaiyang@seu.edu.cn}

\author{Xingyan Zhou}
\address[Xingyan Zhou]{School of Mathematical Sciences, Zhejiang University, Hangzhou 310058,  China}
\email{xy\_zhou@zju.edu.cn;xyzhou1516@163.com }

\begin{document}
\begin{abstract}
We give general sufficient conditions for the Berestycki--Lions conjecture
that the nodal number determines a normalized radial bound state of
$\Delta u+f(u)=0$ in $\R^n$, $n \ge2$. The first criterion yields
a unique exponentially decaying state at every nodal number in the
subcritical regime.
The second weakens the assumptions near zero and allows sublinear
absorption, with finite-radius vanishing. The results cover
$f(s)=|s|^{p-1}s-|s|^{q-1}s$ for
$0<q\le1\le p<p_{\mathrm c}(n)$, $q<p$, where $p_{\mathrm c}(2)=\infty$ and $p_{\mathrm c}(n)=(n+2)/(n-2)$ for $n\ge3$.
%In the subcritical regime, the initial values corresponding to bound
%states form an increasing sequence that determines the nodal
%classification of solutions, with zero continuation after a double zero.
%Every other nonconstant solution converges to a nonzero equilibrium.
The uniqueness proof further streamlines Tang's phase-transition scheme using
differential inequalities, shifted Sturm comparison, and a weighted
integral estimate.
\end{abstract}
\maketitle
\section{Introduction}
\label{sec1}
\subsection{Background}
We consider radial bound states of
\begin{equation}\label{eq:main-eq}
 \Delta u+f(u)=0\quad\hbox{in }\R^n,\qquad
 \lim_{|x|\to\infty}u(x)=0,\qquad n\ge2,
\end{equation}
where $f$ is odd. 
%We give sufficient conditions for the
%Berestycki--Lions uniqueness conjecture: a radial bound state is
%determined by its nodal number, after fixing its center and sign.
%Our results include exponential decay and finite-radius vanishing.
The normalized radial equation is
\begin{equation}\label{eq2}
 u''+\frac{n-1}{r}u'+f(u)=0,\qquad
 u(0)=\alpha>0,\quad u'(0)=0.
\end{equation}
Throughout the paper, set
\begin{equation}\label{eq:critical-exponent}
 p_{\mathrm c}(n)=
 \begin{cases}
 \infty,&n=2,\\
 (n+2)/(n-2),&n\ge3.
 \end{cases}
\end{equation}
A nonzero decaying profile is a bound state. Its nodes are the
simple zeros at positive radii; a double zero followed by zero
extension is not counted. We call a zero-node state a ground state
and write $F(s)=\int_0^s f(t)\,dt$. For each solution, $R$ denotes
the first double-zero radius, with $R=\infty$ if there is none.
We write $u(r,\alpha)$ for the solution continued through simple
zeros and extended by zero after its first double zero. A nodal solution refers to sign-changing solution.

%For our criteria, let
%\[
% \ell:=\lim_{s\to\infty}\frac{sf'(s)}{f(s)}.
%\]
%This limit exists under the assumptions below. We call the growth
%at infinity \emph{subcritical}, \emph{critical}, or \emph{supercritical}
%according as $\ell<\frac{n+2}{n-2}$, $\ell=\frac{n+2}{n-2}$, or
%$\ell>\frac{n+2}{n-2}$, respectively.
%Theorems~A and B share one phase transition proof: in the subcritical
%case, conditions (A1)--(A6) imply conditions (B1)--(B6).
%The critical and supercritical alternative under conditions
%(A1)--(A6) follows separately from the Pohozaev identity.

%The ground state is closely related to   sharp Gagliardo--Nirenberg inequality on $\mathbb R^n (n\ge 3)$:
%\[
%\|\phi\|_{L^{p+1}(\mathbb R^n)}^{p+1}
%\le C_{\text{GN}}
%\,\|\nabla\phi\|_{L^2(\mathbb R^n)}^{\frac{n(p-1)}{2}}
%\|\phi\|_{L^2(\mathbb R^n)}^{p+1-\frac{n(p-1)}{2}},
%\qquad \phi\in H^1(\mathbb R^n),\quad 1<p<\tfrac{n+2}{n-2},
%\]
%where the sharp constant $C_{\text{GN}}$ is attained by the ground state of \eqref{eq:main-eq} when $
% f(u)=-u+|u|^{p-1}u.
%  $ In \cite{Weinstein83}, Weinstein related the sharp interpolation inequality to global existence and blow-up criteria for focusing nonlinear Schr\"odinger equations (NLS).   
% The spectral properties of Schr\"odinger operators associated with the ground state also play a fundamental role in the study of asymptotic stability; see \cite{LY26a,LY26b,schlag2009}   and the references therein.

For $n\ge3$, we recall the classical framework of Berestycki and Lions~\cite{BL1,BL2}. \begin{itemize}
\item  $-\infty < \liminf_{s \to 0} f(s)/s \leq \limsup_{s \to 0} f(s)/s = -m < 0$;
\item  $-\infty \leq \limsup_{s \to \infty} f(s)/s^{(n+2)/(n-2)} \leq 0$;
\item  There exists $\xi > 0$ such that $F(\xi) = \int_0^\xi f(s)\,ds > 0$.
\end{itemize}
Under these general assumptions, Berestycki--Lions \cite{BL1,BL2} established the existence and radial decreasing property of the ground state, and subsequently obtained infinitely many radial bound states (solutions change sign finitely many times and decay to $0$). This naturally raises:
\begin{blconjecture}
For suitable classes of nonlinearities $f$, and for each integer
$k\ge0$, there is exactly one initial value $\alpha>0$ for which
\eqref{eq2} has a bound state in $H^1(\R^n)$ with precisely $k$
simple zeros in $(0,\infty)$.
\end{blconjecture}

The case $k=0$ concerns ground states; $k\ge1$ concerns bound
states. Variational existence does not give this classification.
Restrictions on $f$ are necessary: multiplicity occurs for positive
states~\cite{DDG} and for nodal states~\cite{Herreros,CGH}, even
when the positive state is unique~\cite{Herreros}.
Positive-profile uniqueness includes Coffman's pioneer work \cite{Coffman},
McLeod--Serrin~\cite{MS81,MS87}, and Kwong~\cite{Kwong};
see~\cite{ClemonsJones93} for a geometric proof.
General criteria appear in~\cite{PS83,PS86,ChenLin91,McLeod,KL,CEF},
extensions to radial coefficients and domains
in~\cite{KZ91,Tang03,Yanagida91,NiNussbaum85}, and bounded-domain
uniqueness and multiplicity in~\cite{Ni83,ErbeTang97,OuyangShi99}.
The quasilinear theory~\cite{FLS96,PucciSerrin98,ST00} includes
compact support. %Nodal uniqueness requires these comparisons to continue through zeros and restart at successive extrema.

For the nonlinearity
\begin{equation}\label{eq6}
 f(s)=-s+|s|^{p-1}s,\qquad 1<p<\frac{n+2}{n-2},
\end{equation}
 Tang's breakthrough \cite{Tang} achieves prescribed-node bound state uniqueness
throughout the full energy-subcritical range in  dimension $n\ge3$.
His phase transition method  and induction through
successive extrema provide the foundation of the present paper.
Earlier special cases appear in~\cite{AWY,CLS}. Zhang--Zhang~\cite{ZZ} adapt Tang's method
to $f(s)=s-|s|^{q-2}s$, $1<q<2$, with compactly supported states,
including dimension two. For other recent progress on the uniqueness of positive solutions and bound states, we refer the readers to \cite{SZ, LSZ}. 

%Earlier prescribed-node criteria include
%Cort\'azar--Garc\'ia-Huidobro--Yarur~\cite{CGY11}.  

For $n=2$, Cort\'azar--Garc\'ia-Huidobro--Yarur~\cite[Theorem~1.1]{CGY11} give prescribed-node uniqueness under $(F/f)'\ge0$ for $s>\beta$, together with their sign and regularity assumptions. Our hypotheses imply this inequality. Indeed, the monotonicity of $\sigma$ gives
\[
 sf(s)-(1+\sigma(s))F(s)
 =\beta f(\beta)+\int_\beta^s(\sigma(t)-\sigma(s))f(t)\,dt>0,
\]
so $(F/f)'=1-\sigma F/(sf)>F/(sf)>0$ on $(\beta,\infty)$. Condition (B2) also gives $f'\in L^1(0,1)$. The phase argument below treats all $n\ge 2$ cases within the same framework.

Related ground-state results treat double powers with a negative
highest-power term~\cite{LN20}, fractional operators~\cite{FL13,FLS16},
and Hardy or inverse-square potentials~\cite{MNN,YZZ}.
In particular, Yang--Zeng--Zhang~\cite{YZZ} use shooting at a singular
origin; we work at a regular center. Applications to interpolation
and Schr\"odinger dynamics were discussed
in~\cite{Weinstein83,Weinstein85,DPD02,schlag2009}.

Prescribed-node existence has a separate history,  see \cite{ Nehari61, Ryder67,Strauss,BLP81, JK,MTW,CGY,DGM, GNN}.
 
\subsection{Main results}
The first set of assumptions concerns a regular nonlinearity.
\begin{enumerate}[label=\textbf{(A\arabic*)},leftmargin=18mm]
\item $f\in C^1(\R)$ is odd, and some $b>0$ satisfies
$
 f(s)<0\ (0<s<b), f(s)>0\ (s>b).
$
\item There exists $\beta>b$ such that $F(\beta)=\int_0^{\beta} f(s)ds=0$.
\item $f'(0)<0$.
\item $f'(b)>0$.
\item $(s-b)f'(s)>f(s)$ for every $s>b$.
\item $\sigma(s)=sf'(s)/f(s)$ is decreasing separately on
$(0,b)$ and $(b,\infty)$.
\end{enumerate}
\begin{maintheorem}\label{thm1}
Under conditions (A1)--(A6)\footnote{These conditions   appeared in the second author's undergraduate thesis, where the uniqueness of ground state was obtained.}, for each integer $k\ge0$ there is at most one
normalized radial bound state of \eqref{eq2} with $k$ nodes.
The limit
$
 \ell=\lim_{s\to\infty} {sf'(s)}/{f(s)}
$
exists and lies in $[1,\infty)$. More precisely:
\begin{enumerate}[label=(\roman*)]
\item If $\ell<p_{\mathrm c}(n)$, there is exactly one such state for every $k\ge0$.
\item If $n\ge3$ and $\ell\ge p_{\mathrm c}(n)$, there is no nontrivial radial bound state.
\end{enumerate}
Every state in case (i) has infinite support and decays exponentially
as $r\to\infty$, in the sense of Lemma~\ref{lm:rate}.
\end{maintheorem}

For $n\ge3$, we call the growth at infinity subcritical, critical, or supercritical according as $\ell<p_{\mathrm c}(n)$, $\ell=p_{\mathrm c}(n)$, or $\ell>p_{\mathrm c}(n)$.  The exclusion of radial $H^1$ solution in the \emph{critical} and \emph{supercritical} case  follows from the Pohozaev identity~\cite{Pohozaev}. In dimension two, $\ell<\infty$ follows from the structural assumptions, so case (i) of Theorem~A always applies.

% For $f(s)=-ms+as^p$ on $s>0$, $m,a>0$, $p>1$, one has $\ell=p$.Thus
% Theorem~A includes Tang's model \cite{Tang}.

The second set of assumptions allows sublinear absorption.
\begin{enumerate}[label=\textbf{(B\arabic*)},leftmargin=18mm]
\item $f\in C(\R)\cap C^1(\R\setminus\{0\})$ is odd, and for some
$b>0$,
\[
 f(s)<0\ (0<s<b),\qquad f(s)>0\ (s>b),\qquad f'(b)>0.
\]
\item For constants $c>0$ and $0<\theta\le1$,
$
 f'(s)\sim-c\theta s^{\theta-1}\quad(s\downarrow0).
$
\item $h_1(s):=sf(s)-2F(s)\ge0$ for $0<s<b$.
\item $(s-b)f'(s)>f(s)$ for every $s>b$.
\item $\sigma(s)=sf'(s)/f(s)$ is decreasing on $(b,\infty)$.
\item $\ell=\lim_{s\to\infty}\sigma(s)<p_{\mathrm c}(n)$.
\end{enumerate}
The limit in (B6) is finite and belongs to $[1,\infty)$ by (B4)--(B5). Consequently, (B6) is automatic for $n=2$. No monotonicity of
$\sigma$ is assumed on $(0,b)$.

\begin{maintheorem}\label{thm2}
Under conditions (B1)--(B6), for every integer $k\ge0$ there is exactly one
normalized radial bound state with $k$ nodes. If $\theta=1$, its
support is infinite. If $0<\theta<1$, it reaches
$u=u'=0$ at a finite radius $R$ and is identically zero for $r\ge R$.
For $\theta=1$, the logarithmic decay rate is $\sqrt c$. For
$0<\theta<1$, the state vanishes at order $2/(1-\theta)$ as
$r\uparrow R$. 
\end{maintheorem}

Theorems~A and B share one phase transition proof: in the \emph{subcritical}
case, conditions (A1)--(A6) imply conditions (B1)--(B6), see Lemma \ref{lem1}.
All states in Theorem~B belong to $C^2(\R^n)\cap H^1(\R^n)$.
%In the \emph{subcritical} case, conditions (A1)--(A6) imply conditions
%(B1)--(B6) with $\theta=1$ and $c=-f'(0)$.
%Indeed, (A6) gives $sf'-f\ge0$ below $b$,  
%\begin{equation}\label{eq4}
% sf(s)-2F(s)=\int_0^s\bigl(tf'(t)-f(t)\bigr)\,dt\ge0.
%\end{equation}
%Condition (B3) requires only this primitive inequality; $sf'-f$ may change sign. 
 
For double powers, conditions (A1)--(A6) cover
$f(s)=as|s|^{p-1}-ms$, $a,m>0$, $1<p<p_{\mathrm c}(n)$.
Conditions (B1)--(B6) also cover
\[
 f(s)=a|s|^{p-1}s-m|s|^{q-1}s,
 \qquad a,m>0,\quad 0<q<1\le p<p_{\mathrm c}(n).
\]
This includes the case $p=1$ in \cite{ZZ} and the full
strict mixed range $0<q<1<p<p_{\mathrm c}(n)$ (in dimensions $n\ge3$, see~\cite{YZ26}), without an additional condition on
$p+q$ or a positive lower bound on $q$.
For $q=1$, the decay is exponential. The range
$n\ge3$, $1<q<p<p_{\mathrm c}(n)$, treated in~\cite{CW}, has $f'(0)=0$
and is excluded by (B2);
its decaying classical solutions are not automatically in $H^1$.  For $n=2$, the covered double powers have no finite upper bound on $p$. 
%Table~\ref{tabmodels} in Section~\ref{section5} lists further covered models.  

\begin{corollary} \label{cor3}
Assume conditions (B1)--(B6), or conditions (A1)--(A6) with
$\ell<p_{\mathrm c}(n)$.
Let $\alpha_k=u_k(0)$, where $u_k$ is the unique $k$-node bound state.
Let $a_*\ge\beta$ be the unique positive zero of
$2nF(s)-(n-2)sf(s)$; see Lemma~\ref{lem13}(iii). Here $a_*=\beta$ for $n=2$ and $a_*>\beta$ for $n\ge3$.
Then
$
 a_*<\alpha_0<\alpha_1<\cdots$ and $\alpha_k\to\infty.
$
For $k\ge1$, the bound state $u_k$ has zeros $z_j$ $(1\le j\le k)$ and 
\[
 0<z_1<c_1<\cdots<z_k<c_k<R,\qquad
 \alpha_k>|u(c_1)|>\cdots>|u(c_k)|>\beta.
\]
Every bound state attains its absolute maximum at the origin.
The ground state
is strictly decreasing on $(0,R)$, and the modulus of a $k$-node
state strictly decreases on $(c_k,R)$.

For $0<\alpha<\alpha_0$, the solution is positive and converges to $b$;
it is constant only when $\alpha=b$. For
$\alpha_k<\alpha<\alpha_{k+1}$, it has exactly $k+1$ simple zeros and
%\[
% u(r,\alpha)\to(-1)^{k+1}b,\qquad
% u'(r,\alpha)\to0.
%\]
 crosses its limiting
value  $b$ (or $-b$) infinitely often and converges to $b$ (or $-b$) eventually.
\end{corollary}
For the model $f(u)=|u|^{p-1}u-u$ and $\alpha\in(\alpha_k,\alpha_{k+1})$, Ni \cite{Ni82} already obtained the convergence to $b=1$ (or $-1$) in 1982. We present a slightly different proof in Lemma \ref{lem:Ni}.

\subsection{The phase transition argument}

We use Tang's notation~\cite[Section~2.2]{Tang}. Phase $i$ is
$(c_{i-1},c_i]$, between successive critical points, and contains
the node $z_i$ (simple zero of the bound state). For a $k$-node state, $(c_k,R)$ is the semi-tail
phase, with $R=\infty$ allowed. Then
\[
 \begin{gathered}
 |u(b_i)|=|u(\bar b_i)|=\beta,\quad
 |u(r_i)|=|u(\bar r_i)|=b, \quad
 c_{i-1}<b_i<r_i<z_i<\bar r_i<\bar b_i<c_i.
 \end{gathered}
\]
Here $c_0=0$, and $f(b)=0,F(\beta)=0$. In \cite{Tang}, $b=1, \beta=\alpha_*$.
\begin{center}
\begin{tikzpicture}[x=1cm,y=0.75cm,>=stealth,font=\scriptsize,scale=0.9]
  % axes
  \draw[->,thin] (-0.60,-2.35) -- (-0.60,2.32) node[above] {$u$};
  \draw[->,thin] (-0.60,0) -- (6.50,0) node[right] {$r$};
  
  % levels |u| = \alpha_* and |u| = 1 (truncated at the curve)
  \foreach \y/\xend/\l in {1.5/1.055/{\beta},1/1.644/{b},-1/4.553/{-b},-1.5/5.403/{-\beta}}{
    \draw[densely dashed,gray!65,thin] (-0.60,\y) -- (\xend,\y);
    \node[left,inner sep=1.5pt] at (-0.60,\y) {$\l$};
  }
  
  % the solution on Phase i
  \draw[thick,line cap=round,line join=round]
    (0.000,2.000)
    .. controls (0.124,2.000) and (0.248,1.975) .. (0.372,1.928)
    .. controls (0.486,1.885) and (0.599,1.824) .. (0.713,1.751)
    .. controls (0.827,1.678) and (0.941,1.592) .. (1.055,1.500)
    .. controls (1.154,1.421) and (1.253,1.337) .. (1.352,1.252)
    .. controls (1.449,1.168) and (1.546,1.083) .. (1.644,1.000)
    .. controls (1.860,0.815) and (2.077,0.638) .. (2.294,0.478)
    .. controls (2.531,0.303) and (2.767,0.148) .. (3.004,0.000)
    .. controls (3.263,-0.162) and (3.523,-0.320) .. (3.782,-0.488)
    .. controls (4.039,-0.654) and (4.296,-0.829) .. (4.553,-1.000)
    .. controls (4.689,-1.090) and (4.824,-1.179) .. (4.960,-1.261)
    .. controls (5.108,-1.351) and (5.255,-1.433) .. (5.403,-1.500)
    .. controls (5.544,-1.565) and (5.686,-1.616) .. (5.828,-1.649)
    .. controls (5.952,-1.677) and (6.076,-1.692) .. (6.200,-1.692);
    
  % labelled points, with drop lines to the label row
  \foreach \x/\y/\l in {
      0.000/2.000/{c_{i-1}},
      1.055/1.500/{b_i},
      1.644/1.000/{r_i},
      3.004/0.000/{z_i},
      4.553/-1.000/{\bar r_i},
      5.403/-1.500/{\bar b_i},
      6.200/-1.692/{c_i}}{
    \draw[densely dotted,gray!70,thin] (\x,\y) -- (\x,-2.20);
    \fill (\x,\y) circle (1.15pt);
    \node[below,inner sep=1.5pt] at (\x,-2.20) {$\l$};
  }
  
  % phase label
  \node at (3.10,2.05) {Phase $i$: $u$ or $u$ after reflection};
\end{tikzpicture}
\end{center}

Before the first double zero, $v=\partial_\alpha u$ satisfies
\begin{equation}\label{eq:v}
 v''+\frac{n-1}{r}v'+f'(u)v=0,\qquad v(0)=1,\quad v'(0)=0.
\end{equation}
For sublinear absorption, $f'(u)$ remains integrable at each simple
node, so $v,v'$ continue across it. Phase transition gives exactly
one zero $\tau_i$ of the variation $v$ in each phase, with
$c_{i-1}<\tau_i<r_i$, and renews the comparison signs at $c_i$.
%Both orders of $\tau_i$ and $b_i$ must be allowed.

Tang's key induction quantities are
\begin{equation}\label{eq8}
 \begin{aligned}
 M&=r^{n-1}(u'v-uv'),\qquad
 Q=r^n(u'v'+f(u)v)+(n-2)r^{n-1}u'v,\\
 T_2&=Q-g_2(u)M,\qquad \quad
 g_2(s)=\frac{2F(s)}{sf(s)-2F(s)}\quad(|s|>b).
 \end{aligned}
\end{equation}
For $i\ge2$, the induction passes from
\begin{equation}\label{eq9}
 Q(c_{i-1})>0,\qquad M(c_{i-1})>0,\qquad T_2(c_{i-1})>0
\end{equation}
to the same signs at $c_i$.  Only at the origin these quantities vanish. Reflecting  $(u,v)$ to $(-u,-v)$
preserves these quantities, this avoids the odd and even discussions in \cite{Tang}.

From Sturm comparison, Lemma~\ref{lem14} places the first zero $\tau_i$ of $v$ before
$r_i$ by comparing $v$ with $u-b$. The coefficient inequality
$f'(u)>f(u)/(u-b)$ is exactly (A5) or (B4).
A first-order differential inequality then excludes a second
variation zero. Coupled sign implications carry the argument
through $z_i$; see Lemmas~\ref{ODE} and~\ref{comparison}.
This organizes the sign-continuation arguments of~\cite{Tang,ZZ}
without requiring convexity of $f$.

The regain of $Q(c_i)>0$  follows from the bridge function technique in \cite{Tang}. While $M(c_i)>0$ needs special care\footnote{Indeed, whereas in \cite{Tang} one has \(M(r)>0\) for all \(r>0\), we do not expect this to hold in our case.} under conditions (B1)--(B6), since $sf'-f$
can be negative below $b$. A shifted Wronskian when $u<-b$, gives $M(c_i)>0$ using (B4).
%Under conditions (A1)--(A6) with $l<(n+2)/(n-2)$ the proof can be simplified.

To regain $T_2(c_i)>0$, we set
$u(t_i)=-u(\bar t_i)>\beta$,   $a_i=g_2(u(t_i))$, where $\bar t_i$ is a possible  minimum of $T_2$. From the bridge function technique, the key estimate  is
\begin{equation}\label{eq10}
 T_2(\bar t_i)-T_2(t_i)
 = B_{a_i}(\bar t_i)-B_{a_i}(t_i)=\int_{t_i}^{\bar t_i}\bigl(a_i h_1(u)-2F(u)\bigr)
                   \frac{Q_n}{r(u')^2}\,dr>0,
\end{equation}
where $Q_n=Q+nr^{n-1}u'v, h_1(u)=uf(u)-2F(u)$ and $B_{a_i}$ is defined in Table \ref{tab3}.
For $n=2$, $Q_n=Q_2>0$ on the whole interior of a complete phase, so the positivity of \eqref{eq10} follows directly. For $n\ge3$, energy dissipation compares equal-amplitude slopes. This pairing,
together with (B3) and $g_2'>0$, controls the part after $\tau_i$.
If $b_i<\tau_i$, a weighted integration by parts handles the integration on
$[b_i,\tau_i]$ combined with another new monotone quantity $-r^{n-1}uv/u'$, where $Q_n$ need not be positive;
If $b_i\ge \tau_i$, $Q_n$ is positive and the proof of \eqref{eq10} is  straightforward; see Lemma \ref{lem10}.

For $f(s)=-s+|s|^{p-1}s$,
%\[
% a_i h_1(s)-2F(s)
% =s^2\Bigl[1-\Big(\tfrac{|s|}{u(t_i)}\Big)^{p-1}\Bigr].
%\]
the  estimate \eqref{eq10} therefore gives the integral estimate in
\cite[Lemma~5.4]{Tang}, including $n=3$, $1<p<2$ directly.
It replaces Tang's bounds involving $e$ by the strict decrease of
$-r^{n-1}uv/u'$ and integration by parts against $h_1$.
%Neither pointwise positivity of $Q_n$ before $\tau_i$ nor a bound
%on $\beta/b$ is required. 

%The key estimate \eqref{eq10} still uses
%$n\ge3$. These two return arguments justify phase transition
%under conditions (B1)--(B6).
%%; Section~\ref{section5} compares these conditions with the earlier hypotheses proposed by Tang~\cite{Tang} and Zhang-Zhang~\cite{ZZ}

\subsection{From phase transition to uniqueness of bound states}

A central technique in establishing the uniqueness of bound states is to study the number of simple zeros of the solution $u(r, \alpha)$ to the initial value problem as a function of the initial value $\alpha$. Let $\mathcal{N}(\alpha)$ denote the total number of simple zeros of $u(r, \alpha)$ for $r>0$. 
We list three properties:\\
\noindent  \textsf{nondecreasing}:  $\mathcal{N}(\alpha)$ is increasing with respect to $\alpha$;\\
\noindent  \textsf{pausing}: $\mathcal{N}(\alpha)$ is constant on a small neighbourhood of $\alpha$ if $u(r,\alpha)$ is not a bound state;\\
\noindent \textsf{jumping}: $\mathcal{N}(\alpha_k^+)>\mathcal{N}(\alpha_k)$, provided $u(r,\alpha_k)$ is a  $k$-node  bound state ($k\ge 0$).

For \textsf{nondecreasing}, denote $z_j$ the $j$th simple zero of $u(r,\alpha)$. By Sturm comparison,   $u'(z_j, \alpha)v(z_j, \alpha) > 0$ (Proposition \ref{prop2}). Differentiating $u(z_j,\alpha)$ with respect to $\alpha$ yields $z_j'(\alpha) = - {v(z_j, \alpha)}/{u'(z_j, \alpha)}<0$ showing that all zeros shift leftward as the initial value $\alpha$ increases; consequently, for any $\alpha > \bar{\alpha}$, $u(r, \alpha)$ possesses at least as many zeros as $u(r, \bar{\alpha})$.

For \textsf{pausing}, if $u(\cdot,\alpha)$ is not a bound state, then it eventually oscillates about $b$ or $-b$, and  has a critical point $r_0$ beyond its last zero with $0<|u(r_0,\alpha)|<b$, so that $E(r_0)=F(u(r_0,\alpha))<0$. By energy dissipation, the energy remains negative for $r\ge r_0$. Since $E \ge 0$ at any zero, all zeros must lie in $(0, r_0]$. Because simple zeros are stable under small perturbations, $N$ remains constant in a neighbourhood of $\alpha$.

 For \textsf{jumping}, this property heavily relies on the phase transition result and is proved in Lemma \ref{lem:top}.
  Comparison from a sufficiently large $r_0$   separates solutions with close initial values.  Increasing the initial value produces an additional node, whereas decreasing it produces a positive minimum with negative energy and no later zero. For the finite double zero case (the infinite radius case is similar), both events occur before the reference endpoint shown below.
% 需要 \usepackage{tikz} 和 \usepackage{amsmath}
\begin{center}
\begin{tikzpicture}[x=1.6cm,y=1.40cm,>=stealth,font=\scriptsize]
  \colorlet{cnew}{blue!75!black}   % alpha > alpha_*: the new zero
  \colorlet{cneg}{red!75!black}    % alpha < alpha_*: negative energy at r_alpha
  % the vertical line is r = r_0 (with r_0 > z_k); only [r_0, R] is drawn,
  % the three curves are already separated at r_0 and never cross each other
  \draw[->,thin] (0,-0.10) -- (0,1.85) node[above] {$u$};
  \draw[->,thin] (-0.45,0) -- (5.25,0) node[right] {$r$};
  \node[below left,inner sep=1.5pt] at (0,0) {$r_0$};
  % u(.,alpha), alpha < alpha_*: stays above the axis, energy negative from r_alpha on
  \draw[thick,black!42,line cap=round]
    plot[domain=0:4,samples=80] (\x,{1.28-2.5*(\x/4)+1.5625*(\x/4)^2});
  % u(.,alpha), alpha > alpha_*: one more zero z_{k+1} before R
  \draw[thick,black!68,line cap=round]
    plot[domain=0:4,samples=80] (\x,{0.60-1.12*(\x/4)+0.2*(\x/4)^2});
  % u(.,alpha_*): decreasing, tangent to the axis at R
  \draw[thick,black,line cap=round]
    plot[domain=0:4,samples=80] (\x,{1.0*(1-\x/4)^2});
  % R: double zero of u(.,alpha_*)
  \draw[densely dotted,gray!60,thin] (4.000,0) -- (4.000,-0.52);
  \fill (4.000,0) circle (1.15pt);
  \node[below,inner sep=1.5pt] at (4.000,-0.52) {$R$};
  \node[below right,inner sep=2pt] at (4.06,-0.07) {double zero};
  % alpha > alpha_*: a new simple zero before R
  \draw[densely dotted,cnew!60,thin] (2.400,0) -- (2.400,-0.52);
  \fill[cnew] (2.400,0) circle (1.15pt);
  \node[below,inner sep=1.5pt,cnew] at (2.400,-0.52) {$z_{k+1}$};
  \node[cnew] (newz) at (1.00,-0.30) {$\alpha>\alpha_*$: a new simple zero};
  \draw[cnew,->,thin] (newz.east) -- (2.335,-0.075);
  % alpha < alpha_*: negative energy at the positive minimum r_alpha
  \draw[densely dotted,cneg!60,thin] (3.200,0.280) -- (3.200,-0.52);
  \filldraw[fill=white,thin,cneg] (3.200,0.280) circle (1.15pt);
  \node[below,inner sep=1.5pt,cneg] at (3.200,-0.52) {$r_\alpha$};
  \node[cneg,anchor=west] at (1.4,1.12) {$\alpha<\alpha_*$: $E(r_\alpha)<0$};
  \node[cneg,anchor=west] at (1.4,1.17-0.3) {at the positive minimum $r_\alpha$};
  \draw[cneg,->,thin] (2.85,1.04-0.3) -- (3.165,0.335);
  % key
  \draw[thick,black!42] (3.95,1.62) -- (4.45,1.62) node[right,inner sep=2pt] {$\alpha<\alpha_*$};
  \draw[thick,black]    (3.95,1.34) -- (4.45,1.34) node[right,inner sep=2pt] {$\alpha=\alpha_*$};
  \draw[thick,black!68] (3.95,1.06) -- (4.45,1.06) node[right,inner sep=2pt] {$\alpha>\alpha_*$};
\end{tikzpicture}
\end{center}

These three structural properties provide a complete topological framework to   establish uniqueness. The \textsf{pausing} property ensures that $\mathcal{N}(\alpha)$ is locally constant on open intervals corresponding to non-bound state  solutions, meaning the zero count only changes at the discrete boundaries between these intervals. The \textsf{jumping} property ensures that at any such boundary point, the value of $\mathcal{N}(\alpha)$ strictly increases. Consequently, as $\alpha$ increases from zero to infinity, $\mathcal{N}(\alpha)$ acts as a step function that jumps exactly at the critical values where bound states occur. By the \textsf{nondecreasing} property of $\mathcal{N}(\alpha)$, these jumps must be strictly separated. This precludes the existence of multiple bound states with the same node count and thereby completes the proof of uniqueness.

Section~\ref{sec2} gives the preliminary facts.
Section~\ref{sec7} proves phase transition and uniqueness of the bound states.
Section~\ref{sec11} completes the proof of Theorem~A and then Theorem~B.

\section{Preliminaries}
\label{sec2}

We first reduce the subcritical growth case of Theorem~A to (B1)--(B6).

%\subsection{From conditions (A1)--(A6) to conditions (B1)--(B6)}
%\label{sec3}

\begin{lemma}[Reduction of the regular hypotheses]\label{lem1}
Assume (A1)--(A6). Then
\begin{equation}\label{eq12}
h_1(s):= sf(s)-2F(s)\ge0\qquad(0<s<b).
\end{equation}
The limit $\ell=\lim_{s\to\infty}\sigma(s)$ belongs to $[1,\infty)$. Moreover, if
$\ell<p_{\mathrm c}(n)$,  conditions (B1)--(B6) hold.
\end{lemma}
\begin{proof}
On $(0,b)$, as $\lim_{s\to 0^+}\sigma(s)=1$, (A6) implies  $\sigma(s)\le \sigma(0+)=1$; and $f(s)<0$ implies   $ sf'(s)-f(s)\ge0$. \eqref{eq12} follows from  $(sf(s)-2F(s))'=sf'(s)-f(s)\ge 0$. On $(b,\infty)$,  (A5) and $f(s)>0$ imply
$
 \sigma(s)>s/(s-b)>1.
$
(A6) gives $1\le\ell\le\sigma(s_0)<\infty$ for every fixed $s_0>b$.

(A1) and (A4) give (B1); $f\in C^1(\mathbb{R}/\{0\})$ and (A3) give
(B2) with $\theta=1$, $c=-f'(0)$ therein; \eqref{eq12} yields (B3); (A5)--(A6) give (B4)--(B5);  $\ell<p_{\mathrm c}(n)$  implies (B6).
\end{proof}

%\rev{Condition (A2) follows from (A1) and (A5)
%	by the same argument as in the proof of
%	Lemma~\ref{lem13}~(i).
%}
%
%Subsection~\ref{sec6} uses only local hypotheses, also valid under
%conditions (A1)--(A6) at critical and supercritical growth.

%\subsection{Scalar inequalities}

We use the following even functions:
$$
 h_1(s)=sf(s)-2F(s),\quad
 h(s)=2nF(s)-(n-2)sf(s),\quad
 g_2(s)=\tfrac{2F(s)}{h_1(s)}.
$$
\begin{lemma}\label{lem13}
Assume conditions (B1)--(B6).
\begin{enumerate}[label=(\roman*)]
\item $F$ has a unique positive zero $\beta>b$.
The function $h_1(s)$ is nonnegative on $\R$ and positive for $|s|\ge b$.
\item For $s>b$,
$
 h'(s)=f(s)\bigl((n+2)-(n-2)\sigma(s)\bigr).
$
If $n\ge3$, then on $(b,\infty)$ $h'$ is negative first and positive last, with at most one interval on which it vanishes. If $n=2$, then $h=4F$ and $h'=4f>0$ throughout $(b,\infty)$.

\item The function $h$ has a unique positive zero $a_*\ge\beta$, with equality exactly when $n=2$, and
\[
 h(s)<0\quad(0<s<a_*),\qquad h(s)>0\quad(s>a_*).
\]
\item   
$g_2'(s)>0$ for $s>b$; consequently, $g_2(s)>g_2(\beta)=0$ for $s>\beta$.
\end{enumerate}
\end{lemma}
\begin{proof}(i)
On $(b,\infty)$, condition (B4) gives
\[
 f'>0,\qquad h_1'=sf'-f>0,\qquad
 \left(\frac{f(s)}{s-b}\right)'>0.
\]
 Hence,  for some $C>0$, $f(s)\geq C(s-b)$ for large $s$, consequently $F(s)\to\infty$
	as $s\to\infty$. By (B1) and $F(0)=0$, we know
	$F(s)<0$ on $(0,b]$ and $F'=f>0$ on $(b,\infty)$, which implies $F$ has a unique positive zero $\beta>b$.  (B3) and
$h_1(b)=-2F(b)>0$ prove $h_1(s)\ge 0$.

(ii) For $n\ge3$, use $\sigma(b+)=\infty$, (B5), and (B6). For $n=2$, differentiate $h=4F$ directly.

(iii) If $n=2$, $h=4F$ gives the assertion with $a_*=\beta$. Assume now $n\ge3$. By (B6) and (B4), for some $\delta>0$, $h'\ge\delta (s-b)$ for $s$ large enough, so $h(s)\to\infty$ as $s\to\infty$.
From (B1) and (i), $h=2sf-nh_1<0$ on $(0,b]$. 
%and $h(\beta)=-(n-2)\beta f(\beta)<0$. 
From (ii) and $h(b)<0$, $h$ obtain its negative extreme minimum value after $b$(possible on an interval) and (iii) follows from (ii).

(iv) By (B5), $f/h_1'=1/(\sigma-1)$ is increasing on $(b,\infty)$.
This together with $F(b)<0$ yield
\[
 F(s)=F(b)+\int_b^sf(t)\,dt
 <\frac{f(s)}{h_1'(s)}
    \int_b^s h_1'(t)\,dt 
 <\frac{f(s)h_1(s)}{h_1'(s)}\quad (s>b).
\]
Hence,
$
 h_1(s)^2 g_2'(s)=2f(s)h_1(s)-2F(s)h_1'(s)>0,
$ and $g_2'(s)>0$ for $s>b$ follows.
\end{proof}

We use two elementary comparison principles.  
The second is the Wronskian form of Sturm comparison; see also Ince's
\emph{Ordinary Differential Equations} (Dover, 1956), 
and \cite{Kwong, LY26a, LY26b}.

 \begin{lemma}\label{ODE}
Let $p_0,q\in L^1([a,b])$, with $q\ge0$ almost everywhere, and let
$\beta$ be an absolutely continuous solution of
\begin{equation}\label{beta}
\beta'+p_0\beta=q,\qquad \beta(a)\ge0.
\end{equation}
Then $\beta\ge0$ on $[a,b]$. If $\beta(a)>0$, then $\beta>0$
on $[a,b]$. If $q>0$ almost everywhere on $(a,b)$, then
$\beta>0$ on $(a,b]$, including $a$ only when $\beta(a)>0$.
\end{lemma}
\begin{proof}
This follows from
$
\exp(\int_a^r p_0(t) dt) \beta(r)=\beta(a)+\int_a^r \exp(\int_a^s p_0(t) dt) q(s) ds.
$
\end{proof}

\begin{lemma}[Sturm comparison]\label{comparison}
Let $U,V$ solve
\begin{align}
 U''+fU'+gU=0, \qquad
 V''+fV'+GV=0, 
\end{align}
with locally integrable coefficients. Suppose $U,V$ are nonzero on
$[\mu,\nu)$, the coefficients are integrable near $\mu$, and
$
 G\ge g 
$ almost everywhere on $(\mu,\nu)$.
Then
\begin{equation}\label{eq:2.4}
 \frac{V'(\mu)}{V(\mu)}\le\frac{U'(\mu)}{U(\mu)}
\qquad \Longrightarrow \qquad
 \frac{V'(x)}{V(x)}\le\frac{U'(x)}{U(x)}
 \qquad(\mu<x<\nu).
\end{equation}
Equality at $x$ holds precisely when equality holds in
\eqref{eq:2.4} and $G=g$ almost everywhere on $(\mu,x)$;
in that case $V=CU$ on $[\mu,x]$ for a nonzero constant $C$.

At a singular or zero endpoint, replace \eqref{eq:2.4} by
$\lim_{t\downarrow\mu}p(t)(U(t)V'(t)-U'(t)V(t))\le0$,
after choosing the signs so that $UV>0$ on $(\mu,\nu)$, where
$p=\exp(\int_{x_0}^x f)$ and $x_0\in(\mu,\nu)$.
The same conclusion holds. Equality requires a zero endpoint limit
and $G=g$ almost everywhere up to $x$, and then $V=CU$ on $(\mu,x]$.
\end{lemma}
%\begin{proof}
%Choose signs so that $U,V>0$, and put $W=p(UV'-U'V)$. Then
%\[
% W'=-p(G-g)UV\le0,\qquad
% \frac{V'}V-\frac{U'}U=\frac{W}{pUV}.
%\]
%Integrating from $\mu$, or taking the stated endpoint limit, proves
%\eqref{eq:2.5}. Equality requires a zero initial Wronskian and
%$G=g$ almost everywhere up to $x$. Then $W=0$ there, so
%$(V/U)'=0$. Conversely, these two conditions give equality.
%\end{proof}

%\subsection{Energy and Pohozaev identities}

For a solution $u$ of \eqref{eq2} and  $v$ of \eqref{eq:v}, we use the following quantities
and radial derivatives.

\begin{table}[htbp]\label{tab3}
\centering
\caption{List of auxiliary functions and their derivatives}
\renewcommand{\arraystretch}{1.3}   % 行距总开关：1.0 为默认，越大越松
\begin{tabular}{lll}
\hline
Quantity & Definition & Derivative \\
\hline
$E(r)$    & $\tfrac{1}{2}u'^2(r)+F(u)$ & $-(n-1)\tfrac{u'^2(r)}{r}$ \\
$M(r)$    & $r^{n-1}\bigl(u'v-uv'\bigr)$ & $r^{n-1}\bigl[uf'(u)-f(u)\bigr]v$ \\
$Q(r)$    & $r^{n}\bigl[u'v'+f(u)v\bigr]+(n-2)r^{n-1}u'v$ & $2r^{n-1}f(u)v$ \\
$Q_1(r)$  & $Q(r)+r^{n-1}u'v$ & $r^{n-1}\bigl[u'v'+f(u)v\bigr]$ \\
$Q_2(r)$  & $Q(r)+2r^{n-1}u'v$ & $2r^{n-1}u'v'$ \\
$Q_n(r)$  & $Q(r)+nr^{n-1}u'v$ & $r^{n-1}\bigl[nu'v'-(n-2)f(u)v\bigr]$ \\
$J(r)$    & $M(r)-h_1(u)\tfrac{r^{n-1}v}{u'}$ & $-h_1(u)\tfrac{Q_n(r)}{r\,u'^2}$ \\[2pt]
$T_2(r)$  & $Q(r)-g_2(u)M(r)$ & $-g_2'(u)u'\cdot J(r)$ \\
$B_a(r)$ & $\begin{aligned}[t]
 &Q-aM 
 -\bigl(2F(u)-ah_1(u)\bigr)\tfrac{r^{n-1}v}{u'}
 \end{aligned}$ & $\bigl(ah_1(u)-2F(u)\bigr)\frac{Q_n}{r(u')^2}$ \\
\hline
\end{tabular}
\end{table}

 Direct computations also give
\begin{equation}\label{eq42}
 \left(\frac{v}{u'}\right)'=\frac{Q_1}{r^n(u')^2},\qquad
 \left(\frac{r^{n-1}v}{u'}\right)'=\frac{Q_n}{r(u')^2},\qquad
 \left(\frac{Q}{r^{n-1}u'}\right)'
       =\frac{f(u)Q_2}{r^{n-1}(u')^2}.
\end{equation}
 Denote $P=2r^nE+(n-2)r^{n-1}uu'$ and $\omega=-ru'/u$. We also have
\begin{align}\label{eq45}
 B_0 = Q_1-2E\frac{r^{n-1}v}{u'}, \quad
 Q-\frac{Pv}{u}  = \omega J, \quad
 T_2'  = g_2'(u)\bigl(h_1(u)r^{n-1}v-u'M\bigr).
\end{align}
%This formula holds also at critical points, where the expression for $T_2'$ in Table~\ref{tab3} is not used.
%\subsection{Two comparison principles}\label{sec5}

%For one state, assume $n\ge3$ and
%\begin{equation}\label{eq26}
% f'(s)\sim-c\theta s^{\theta-1}\quad(s\downarrow0),
% \qquad c>0,\quad 0<\theta\le1.
%\end{equation}
%Assume also that $f$ is continuous and odd, $C^1$ away from zero,
%and negative for small $s>0$. 

For $\alpha>0$, the solution $u(r,\alpha)$ depends $C^1$ on
$\alpha$  on each fixed compact interval
before its first double zero. The \emph{energy dissipation} ($E(r)$ is decreasing) gives
uniform boundedness of $u,u',u''$. For $\alpha_j\to\alpha>0$, these bounds give subsequential
$C^1$ limits on bounded radial intervals; each limit agrees with
$u(r,\alpha)$ up to its first double zero.

	We next explore the limiting behaviours of $u$ near $R$. Integrating  (B2)   gives
\begin{equation}\label{eq27}
 f(s)\sim-cs^\theta,
 \qquad F(s)\sim-\frac{c}{1+\theta}s^{1+\theta}
 \quad(s\downarrow0).
\end{equation}
\begin{lemma}\label{lm:rate}
Let $u$ be a nontrivial bound state.
Reflecting $u$ to $-u$ if necessary, we may assume
that $u>0$ on its last nodal interval.
Then $u(r)\to 0$ as $r\to R$ ($R$ is the possible double zero).
For $R<\infty$, its classical zero extension
satisfies $u(R)=u'(R)=0$. Near $R$,
\[
u>0,\qquad u'<0,\qquad u''>0.
\]
If $0<\theta<1$, then $R<\infty$, and with
$\gamma=2/(1-\theta)>2$ and $A_\theta=(c/(\gamma(\gamma-1)))^{1/(1-\theta)}$,
\begin{align}\label{eq28}
 u(r)\sim A_\theta(R-r)^\gamma,
 \qquad -u'(r)\sim\gamma A_\theta(R-r)^{\gamma-1},
 \qquad |f'(u(r))|=O((R-r)^{-2});\\
 u''(r)\sim\gamma(\gamma-1)A_\theta(R-r)^{\gamma-2},\qquad
 \frac{u'(r)}{u(r)}\sim-\frac{\gamma}{R-r}. \label{limit0}
\end{align}
If $\theta=1$, then $R=\infty$ and  for every  $0<\kappa<\sqrt c$,
\begin{align}\label{eq29}
 -\tfrac{u'(r)}{u(r)}\to\sqrt c,
 \quad
 u(r)+|u'(r)|=O(e^{-\kappa r}),
 \quad 
 \lim_{r\to\infty}\tfrac{\ln u(r)}r
 =\lim_{r\to\infty}\tfrac{\ln |u'(r)|}r=-\sqrt c.
\end{align}
In both cases,
$
 {|F(u(r))|}/{|u'(r)|}
 =O\bigl(u(r)^{(1+\theta)/2}\bigr).
$
\end{lemma}

\begin{proof}
Choose $r_0>0$ large enough so that $f(u)<0$ on $(r_0,R)$. As
$
 (r^{n-1}u')'=-r^{n-1}f(u)>0,
$
$u'\ge0$ at one point would force $u'>0$ afterwards, contrary to
$u\to0$. Hence $u'<0$ and
$u''=-(n-1)u'/r-f(u)>0$. Thus $u'\uparrow0$ when $R=\infty$;
for finite $R$, $u'(R-)=0$.
Also,
\begin{align}\label{eq31}
 0<E(r)=\int_r^R\tfrac{n-1}{s}(u')^2(s)\,ds
 \le-\tfrac{n-1}{r}u'(r)\int_r^R -u'(s)\,ds
 =-\tfrac{n-1}{r}u'(r)u(r).
\end{align}
Put $m=(1+\theta)/2$.  By \eqref{eq27},
$a u^{2m}\le-F(u)\le A u^{2m}$ near $R$, with $0<a<A$.
Consequently
\[
 a u^{2m}  \le
 \tfrac12 (u')^2\le-\frac{n-1}{r}u'u+A u^{2m}.
\]
As $r\ge r_0$ and $m\le1$, solving this inequality  
gives constants $a_1,A_1>0$ such that
\begin{equation}\label{eq32}
 a_1u^m\le -u'\le A_1u^m.
\end{equation}

For $\theta<1$, since $(u^{1-m})'\le-(1-m)a_1<0$, we have $R<\infty$.
As $r\uparrow R$, $E(r)\to 0$, so $\frac12(u')^2=-F(u)+o(u^{2m})$.
Since $F(u)\sim -\frac{c}{1+\theta}u^{1+\theta}=-\frac{c}{2m}u^{2m}$ by \eqref{eq27}, it follows that $-u'\sim \sqrt{\frac{c}{m}}u^m$.
Integrating up to \(R\) gives $u(r)\sim A_\theta(R-r)^\gamma$, and the estimates for $u'$ and $u''$ follow by differentiation. The third estimate in \eqref{eq28} follows from $\gamma(\theta-1)=-2$.

For $\theta=1$, $-u'\le A_1u$ excludes a finite double zero. This bound
and \eqref{eq31} yield $E(r)/u(r)^2\to 0$ as $r\to\infty$.
By \eqref{eq27}, $F(u)/u^2\to-c/2$ and $-u'/u\to\sqrt c$.
For $0<\kappa<\sqrt c$, eventually $u'\le-\kappa u$;
integration and $-u'\le A_1u$ give \eqref{eq29}, which in turn implies \eqref{limit0}.

The last assertion follows from the asymptotics of $F$ and $u'$.
\end{proof}

For $\theta=1$, the sharper asymptotic expansion
	$
	u(r)=Ar^{-(n-1)/2}e^{-\sqrt{c}r}(1+o(1))
	$
	requires stronger assumptions on $f(s)+cs$ near zero,
	whereas \eqref{eq29} is sufficient for our purposes. 
	%For a fixed $f$, all bound states have the same limiting exponential decay rate, while the coefficients may depend on the particular state. %For $\theta<1$, the leading coefficient in
%	Corollary~\ref{cor2p6} depends only on $c$ and $\theta$,
%	whereas the support radius may depend on the
%	particular state.} 
\begin{proposition}[\cite{Tang}] \label{2p10}
	(i) If $u$ is a ground state, then $\alpha > a_*$ and  $u'(r) < 0\; (0<r<R)$. \\
	(ii) If $u$ is a nodal solution with exactly $k \ge 1$ simple zeros $z_1 < z_2 < \cdots < z_k$, then $u$ has $k$ critical points in $[0, z_k]$, labelled as $0 = c_0 < c_1 < c_2 < \cdots < c_{k-1}$, with $c_i \in (z_i, z_{i+1})$, $1 \le i \le k-1$, and $u(0) > |u(c_1)| > \cdots > |u(c_{k-1})| > \beta$. In addition, if $u$ is a bound state, then there is a unique critical point $c_k\in(z_k,R)$ with $|u(c_{k-1})| > |u(c_k)| > \beta$. \\
	(iii) Every solution has finitely many simple zeros.
\end{proposition}
For (i) and (ii), one can check Proposition 2.2 in \cite{Tang}. 
For (iii), the boundedness of $u'$ and energy dissipation rule out accumulation of nodes at a finite radius. For the behaviour at infinity, the finiteness of the nodal number was treated in two separate cases in \cite{CGH, DGM, Tang}, depending on the limit of $E(r)$ as $r\to\infty$. 

\begin{lemma} \label{lem:Ni}
 Suppose  $u(r) \not\equiv b$. If $E(\bar{r}) \le 0$ and $u(\bar{r}) > 0$ at some $\bar{r} \ge 0$, then $u(r) \in (0, \beta)$ and it oscillates about $u\equiv b$ in $(\bar{r}, \infty)$: there are a sequence of critical points of $u$, $\tilde{c}_1 < \tilde{c}_2 < \cdots$, along which $\beta> u(\tilde{c}_1) > u(\tilde{c}_3) > \cdots > b$, and $0 < u(\tilde{c}_2) < u(\tilde{c}_4) < \cdots < b$. In addition, $u(r)\to b$ as $r\to\infty$.
 If $E(\bar{r}) \le 0$ and $u(\bar{r}) < 0$ at some $\bar{r} \ge 0$,  the same can be said for $-u$. 
\end{lemma} 
\begin{proof}
Indeed, for $n\ge3$, the fact that $u$ oscillates about $b$ infinitely many times follows from \cite[Proposition 2.3]{Tang}. Using Sturm comparison (Lemma \ref{comparison}), one can give an alternative proof, see   \cite{Ni82, Kwong}.
For $n=2$, setting $y=\sqrt r\,(u-b)$ gives
\[
 y''+\left(\frac{f(u)}{u-b}+\frac{1}{4r^2}\right)y=0,
\]
where the quotient is extended by $f'(b)$ at $u=b$ and has a positive lower bound by energy dissipation. The correction $1/(4r^2)>0$ allows the same Sturm comparison argument.

We focus on  $u(r)\to b$ as $r\to\infty$. Since $u(\tilde{c}_{2k-1}) > u(\tilde{c}_{2k+1}) > b$ ($k=1,\dots$), we have $\lim_{k\to\infty} u(\tilde{c}_{2k-1}) = b_p \ge b$. 
Similarly, $u(\tilde{c}_{2k}) < u(\tilde{c}_{2k+2}) < b$ ($k=1,\dots$), we have $\lim_{k\to\infty} u(\tilde{c}_{2k}) = b_m \le b$.
The conclusion is equivalent to show $b_p = b_m = b$. Suppose otherwise that $b_p > b > b_m$.

 Let $\tau_k \in (\tilde{c}_{2k}, \tilde{c}_{2k+1})$ such that $u(\tau_k) = b$. From energy dissipation, $\lim_{r\to\infty} E(r) = F(b_p) $, 
 $$
 E(\tau_k) = \frac{u'(\tau_k)^2}{2} + F(b) 
\implies \lim_{k\to\infty} u'(\tau_k)  = \sqrt{2(F(b_p) - F(b))} := \eta_0.
 $$
 Energy dissipation  implies   $ u, u', u''$ are uniformly bounded, thus $u$ and $u'$ are uniformly continuous.
For $k\ge k_0$ ($k_0$ sufficiently large),  $ 0<\epsilon <\min\{b_p-b,b-b_m\}$ such that $u(\tau_k^+) = b+\epsilon$, $u(\tau_k^-) = b-\epsilon$, 
and for all $r \in [\tau_k^-, \tau_k^+]\subset (\tilde{c}_{2k}, \tilde{c}_{2k+1})$, $\eta_0/2< u'(r)  <2\eta_0$. Then, 
%(Note: $\epsilon$ depends on $b_p, \eta_0$ only). 
\begin{align*}
E(0) - E(\infty) &= \int_0^\infty \frac{n-1}{r}(u')^2 \, dr \ge \sum_{k=1}^\infty \int_{\tau_k^-}^{\tau_k^+} \frac{(n-1)(u')^2}{r} \, dr \\
&\ge \sum_{k=k_0}^\infty \frac{\eta_0 (n-1)}{2 \tau_k^+}  \int_{\tau_k^-}^{  \tau_k^+} u'(r) \, dr  =  \eta_0 (n-1)\epsilon  \sum_{k=k_0}^\infty \frac{1}{\tau_k^+}.
\end{align*}
%Both $\{\tau_k^+\}$ and $\{\tau_k^-\}$ diverge; 
By the mean value theorem, we have
$$
u(\tau_k^+) - u(\tau_k^-) = u'(\xi_k)(\tau_k^+ - \tau_k^-) \quad \implies \quad \frac{\epsilon}{\eta_0} \le \tau_k^+ - \tau_k^- \le \frac{4\epsilon}{\eta_0};
$$
$$
\tfrac{|  u'(\tilde{c}_{2k+1})-u'(\tau_k^+)|}{ \tilde{c}_{2k+1}-\tau_k^+ } = |u''(\tilde\xi_k)| = \left|f(u) + \tfrac{n-1}{\tilde\xi_k}u'\right| \ge \tfrac{f(b+\epsilon)}{2} \quad \implies \quad \tilde{c}_{2k+1}-\tau_k^+\le \tfrac{4\eta_0}{f(b+\epsilon)}.
$$
 Similarly, $\tau_k^- -\tilde c_{2k}\le 4\eta_0/m_\epsilon$.
Here $m_\epsilon:=\min_{s\in[u(\tilde c_2),\,b-\epsilon]}|f(s)|>0$. 
Hence, $\tilde c_{2k+1}-\tilde c_{2k}$ is uniformly bounded and so is $\tilde c_{2k}-\tilde c_{2k-1}$. %=\tilde c_{2k+1}-u(\tau_k^+) +u(\tau_k^+) - u(\tau_k^-)+ u(\tau_k^-)-\tilde c_{2k}
Consequently, $\sum_{k=k_0}^\infty 1/\tau_k^+$ diverges, contradicting $E(0) - E(\infty) < \infty$. This contradiction completes the proof.
\end{proof}

%The next two lemmas hold under conditions (B1)--(B6), and also under
%conditions (A1)--(A6) at every growth rate. Indeed, $F$ is coercive,
%$f'(s)>0$ above $b$, and $-f(s)\ge c_0s$ near zero for some $c_0>0$.
%Energy therefore bounds every solution and its derivative.

%\rev{A decreasing positive branch cannot turn before reaching
%	zero, since at the first turning point we would have
%	$u''\geq 0$, whereas $E>0$ implies $u>\beta$ and
%	hence $u''=-f(u)<0$.}

%For a bound state, $P(R-)=0$, directly if $R<\infty$ and by
%Lemma~\ref{lm:rate} if $R=\infty$.

%\rev{We adapt Tang's positivity argument~\cite[Proposition~2.5]{Tang}.}

We recall several  Pohozaev identities \cite{Pohozaev, Tang}.
\begin{align*}
&P:=2r^nE+(n-2)r^{n-1}uu',\quad P_1:=P+r^nh_1(u),\quad P_2:=P-\frac{r^n}{n}h(u);\\
&P'=r^{n-1}h(u),\quad P_2'=-\frac{r^n}{n}u'h'(u)
\end{align*}

%using \eqref{eq37} at small amplitudes.

\begin{lemma}  \label{lem6}
On $(0,R)$ for a bound state, or $(0,z_j]$ for a solution with $j$ simple zeros,
\begin{equation}\label{eq36}
 P>0,\qquad P_1>0,\qquad P_2\ge0
\end{equation}
Here $P_2>0$ for $n\ge3$.
  The quotient $P/r^n$ strictly decreases on $(0,R)$,
or $(0,z_j]$; $\omega=-ru'/u$ strictly
increases on each interval where $u\ne0$. 
\end{lemma}
For a proof when $n\ge3$, see Proposition 2.5 in \cite{Tang}.
For $n=2$, $P=2r^2E>0$, $P_1=P+r^2h_1(u)>0$ and $P_2=r^2(u')^2\ge0$.
The identities $\omega'=P_1/(ru^2)>0$ and $(P/r^2)'=-2(u')^2/r$ give the claimed strict monotonicity, since critical radii are isolated.
%\begin{proof}\rev{Suppose that $\alpha\leq a_*$. By Lemma~\ref{lem13}(iii),
%	$P'<0$ on the first outgoing branch.
%	Since $P(0)=0$, this contradicts the fact that $P$
%	is positive at a simple zero and vanishes at $R$.}
%Thus $\alpha>a_*$. On the first outgoing branch, $P$ increases
%first and decreases last. Its terminal value is positive at a
%simple zero and zero at $R$, so $P>0$ inside.
%On a return branch,
%\[
% P=2r^nE+(n-2)r^{n-1}uu'>0.
%\]
%Every later outgoing branch has the same increase--decrease pattern,
%allowing either part to be absent. Its initial value is positive; its terminal value is positive at a
%simple zero and zero at $R$. Hence $P>0$ inside. Lemma~\ref{lem13}(i)
%then gives $P_1>0$.
%
%For $0<|u|\le b$,
%\begin{equation}\label{eq37}
% P_2=P+r^n\left(h_1(u)-\frac2nuf(u)\right)>0.
%\end{equation}
%Indeed, the added term is positive below $b$ and equals $r^nh_1(b)>0$
%at $|u|=b$. At a simple zero, $P_2=P=r^n(u')^2>0$.
%For $U=|u|>b$, use $u'h'(u)=U'h'(U)$ and Lemma~\ref{lem13}(ii):
%$P_2$ increases first and decreases last on each monotone branch,
%with a possible plateau. Its endpoint values are positive since
%\[
% P_2(c_i)=\frac{n-2}{n}c_i^n u(c_i)f(u(c_i))>0
% \qquad(i\ge1).
%\]
%On the first branch, $P_2(0)=0$ and $\alpha>a_*$ give strict
%initial increase. This proves \eqref{eq36}.
%
%Finally, where $u\ne0$,  $\omega' = P_1 / (r^{n-1} u^2) > 0$, and $(P / r^n)' = -n P_2 / r^{n+1} < 0$.
%%\begin{equation}\label{eq38}
%% \omega'=\frac{P_1}{r^{n-1}u^2}>0, \qquad \left(\frac{P}{r^n}\right)'=-\frac{nP_2}{r^{n+1}}<0.
%%\end{equation}
%\end{proof}
%

\section{Phase transition and prescribed-node uniqueness}
\label{sec7}

Throughout this section assume conditions (B1)--(B6).
By Lemma~\ref{lem1}, the argument also applies under conditions (A1)--(A6) when
$\ell<p_{\mathrm c}(n)$.

\begin{proposition} \label{prop1}
Assume (B1)--(B6). Let $\mathcal{N}(\alpha)$ denote the number of simple zeros of $u(r, \alpha)$ in $(0, \infty)$. Then\\
\noindent  \textbf{ nondecreasing}:  $\mathcal{N}(\alpha)$ is nondecreasing with respect to $\alpha$;\\
\noindent  \textbf{ pausing}: $\mathcal{N}(\alpha)$ is constant on a small neighbourhood of $\alpha$ if $u(\cdot,\alpha)$ is an oscillatory solution.\\
\noindent \textbf{ jumping}: $\mathcal{N}(\alpha_k^+)>\mathcal{N}(\alpha_k)$, provided $u(r,\alpha_k)$ is a  $k$-node  bound state($k\ge 0$).\footnote{The existence of $\alpha_k$ is ensured  by the existence theorem of  Cortázar,   García-Huidobro and  Yarur in \cite{CGY}.}
\end{proposition}
\begin{proof} 
The nondecreasing and pausing properties of $\mathcal{N}(\alpha)$ were briefly discussed in the introduction. For $n\ge3$, compare \cite[Lemma~3.1]{Tang}. The jumping property follows from Lemma \ref{lem:top}.
For all $n\ge2$, a solution which is not a bound state eventually has negative energy.
Indeed, otherwise each critical point of $|u|$ on the last nodal interval is a strict maximum above $\beta$.
Thus $|u|$ is eventually monotone and bounded. As $E$ converges, $u'\to0$, so \eqref{eq2} forces the limit of $|u|$ to be a zero of $f$. Since $F(b)<0$, this limit must be zero, a contradiction.

For $j\ge1$, the set $\{\alpha:\mathcal N(\alpha)\ge j\}$ is open by persistence of simple zeros.
At a finite right endpoint $\alpha_*$ of a component, $\mathcal N(\alpha_*)<j$.
By pausing or Lemma~\ref{lem:top}(2), the same count holds immediately to the left, a contradiction.
Hence $\mathcal N$ is nondecreasing.
\end{proof}

We use Tang's phase labels~\cite[Section~2.2]{Tang}, with $b,\beta$
in place of $1,\alpha_*$. No sign of $sf'(s)-f(s)$ is assumed below $b$.

\subsection{Phases}

For a $k$-node bound state, write its zeros as $z_1<\cdots<z_k$
and its critical points as $0=c_0<c_1<\cdots<c_k<R$. Set
\[
 (0,R)=\bigcup_{i=1}^{k}\underbrace{(c_{i-1},c_i]}_{\text{Phase }i}
       \ \cup\ \underbrace{(c_k,R)}_{\text{semi-tail phase}}.
\]
For $k=0$, the semi-tail phase is all of $(0,R)$.
For a solution restricted to $[0,z_j]$, use
\[
 (0,z_j]=\bigcup_{i=1}^{j-1}(c_{i-1},c_i]
       \ \cup\ \underbrace{(c_{j-1},z_j]}_{\text{semi-phase }j}.
\]
Only extrema preceding $z_j$ are used. In a complete phase, set
\[
 \begin{gathered}
 |u(b_i)|=|u(\bar b_i)|=\beta,
 \qquad |u(r_i)|=|u(\bar r_i)|=b,\qquad
 c_{i-1}<b_i<r_i<z_i<\bar r_i<\bar b_i<c_i.
 \end{gathered}
\]
Odd phases decrease; even phases increase. The semi-phase and semi-tail
phase use only the outgoing labels $b_j,r_j$ and $b_{k+1},r_{k+1}$,
respectively. Write $\tau_i$ for the variation zero in Phase $i$.
%Its order relative to $b_i$ is unrestricted.

\begin{proposition}[Phase transition]\label{prop2}
Let $v=\partial_\alpha u$.
\begin{enumerate}[label=(\roman*)]
\item If a solution has first $j$ simple zeros $z_1<\cdots<z_j$, then $v$ has
exactly $j$ zeros on $[0,z_j]$, one
$\tau_i\in(c_{i-1},r_i)$ for each $1\le i\le j$. Moreover,
\[
 u'(\tau_i)v'(\tau_i)>0,\qquad u'(z_i)v(z_i)>0,
\]
and $Q(c_i),M(c_i),T_2(c_i)>0$ for $1\le i<j$.
\item If $u$ is a $k$-node bound state, then $v$ has exactly one
zero in every complete phase and one further zero
$\tau_{k+1}\in(c_k,r_{k+1})$ in the semi-tail phase. At each
$c_i$, $1\le i\le k$,
\[
 Q(c_i)>0,\qquad M(c_i)>0,\qquad T_2(c_i)>0.
\]
Beyond $\tau_{k+1}$ one has $uv<0$. On
$(\max\{b_{k+1},\tau_{k+1}\},R)$, one has $Q_1,Q_n>0$ and
$B_0\ge\delta_0>0$ for some $\delta_0$.
\end{enumerate}
\end{proposition}

\subsection{Phase Transition} This subsection is the heart of the phase transition scheme developed by Tang \cite{Tang}. We shall use Lemmas \ref{ODE} and \ref{comparison} to streamline the proof.

Using the Sturm comparison lemma (Lemma \ref{comparison}), we give a direct alternative proof of the following lemma; see also \cite[Lemmas~4.1 and 5.2]{Tang}.
\begin{lemma}[The first zero of the variation]\label{lem14}
Consider the part of a phase from $c_{i-1}$ to $r_i$.
For $i\ge2$, assume $Q(c_{i-1}),M(c_{i-1})>0$; for $i=1$,
use $c_0=0$, $v(0)=1$, and $v'(0)=0$.
Then $v$ changes sign at its first zero
$\tau_i\in(c_{i-1},r_i)$, with $u'(\tau_i)v'(\tau_i)>0$, and for $c_{i-1}<r<\tau_i$,
\[
 \begin{gathered}
 uf(u)>0,\qquad f'(u)>0,\qquad uv>0,\qquad u'v'>0,\\
 uu'<0,\qquad \qquad uv'<0,\qquad u'v<0,\qquad vv'<0
.
 \end{gathered}
\]
\end{lemma}
\begin{proof}
Reflect $(u,v)$ to $(-u,-v)$  if necessary so that $u(c_{i-1})>\beta$.
For $i\ge2$,
\[
 Q(c_{i-1})=c_{i-1}^nf(u(c_{i-1}))v(c_{i-1})>0,\qquad
 M(c_{i-1})=-c_{i-1}^{n-1}u(c_{i-1})v'(c_{i-1})>0,
\]
so $v(c_{i-1})>0$ and $v'(c_{i-1})<0$.
On $(c_{i-1},r_i)$, (B4) gives
$f'(u)>f(u)/(u-b)>0$. The shifted Wronskian
\[
 W=r^{n-1}\bigl((u-b)v'-u'v\bigr)
\]
satisfies
\begin{equation}\label{Wd}
 W'=-r^{n-1}\bigl((u-b)f'(u)-f(u)\bigr)v<0
 \qquad\text{while }v>0.
\end{equation}
Its initial value is negative for $i\ge2$ and zero for $i=1$;
in the latter case integrate from the origin. Thus
\[
 \frac{v'}v<\frac{u'}{u-b}<0
 \qquad(c_{i-1}<r<r_i,\ v>0).
\]
If $v$ stayed positive up to $r_i$, then \eqref{Wd} yields
$
0> W(r_i)=-r_i^{n-1}u'(r_i)v(r_i)\ge0,
$
a contradiction. Hence, $\tau_i<r_i$.   Uniqueness of the linear ODE gives
$v'(\tau_i)<0$. All stated signs now follow from
$u>b$, $u'<0$, $v>0$, $v'<0$ before $\tau_i$.
\end{proof}

\begin{lemma}[Transition through one phase]\label{lem7}
Consider a complete phase $[c_{i-1},c_i]$ oriented so that $u(c_{i-1})>\beta$,
$u'<0$ on $(c_{i-1},c_i)$, and $u(c_i)<-\beta$.
For $i=1$ use the original variation data; for $i\ge2$ suppose
$Q(c_{i-1}),M(c_{i-1}),T_2(c_{i-1})>0$. Then $Q_1,Q_2>0$ on $(c_{i-1},c_i]$ and $v$ has exactly one zero in $(c_{i-1},c_i)$,
before $u=b$. Denote this zero by $\tau_i$.  $Q(\bar b_i)>Q(b_i)>0$, and $Q(c_i),M(c_i)>0$.
Here $u(b_i)=\beta$ and $u(\bar b_i)=-\beta$.
The conclusions remain valid up to a simple zero after $c_i$ or for
$r<R$ in the semi-tail phase of a bound state.
\end{lemma}
\begin{proof}
%\rev{The sign-continuation scheme follows Tang~\cite[Section~5.7]{Tang},
%with a shifted comparison on the returning branch.}
For $i=1$, since $r=0$, we have 
$$Q(0)=M(0)=T_2(0)=0.$$ For $i\ge2$, assume
\begin{equation}\label{eq47}
 Q(c_{i-1})>0,\qquad M(c_{i-1})>0,\qquad T_2(c_{i-1})>0.
\end{equation}
Replacing $(u,v)$ by $(-u,-v)$ preserves $Q,M,T_2$, so we may assume  $u(c_{i-1})>\beta$ throughout.

\textsf{Step 1.}
We prove $Q,Q_1,Q_2, M,T_2>0$ on $(c_{i-1},\tau_i]$.
Lemma~\ref{lem14} gives $c_{i-1}<\tau_i<r_i$ and
$u>b$, $u'<0$, $v>0$, $v'<0$ before $\tau_i$.
 Table~\ref{tab3} gives $M',Q',Q_1',Q_2'>0$ before $\tau_i$, thus
\[
 M,Q,Q_1,Q_2>0\qquad(c_{i-1}<r\le\tau_i).
\]
 Also $h_1>0$, $v>0$, $u'<0$ give $J>M>0$ before $\tau_i$,
while $J(\tau_i)=M(\tau_i)>0$. 
Lemma~\ref{lem13}(iv) and \eqref{eq45} yield $T_2'>0$ and hence
$T_2(\tau_i)>T_2(c_{i-1})\ge0$.%, with equality at the starting point only for $i=1$.  

\textsf{Step 2.}
We prove $Q,Q_1,Q_2,M,T_2>0$ on $(c_{i-1}, \max\{b_i,\tau_i\}]$.
Rewriting $Q$ gives 
\begin{equation}\label{eq48}
 (-v)'-\left(\frac{u''}{u'}+\frac1r\right)(-v)
 =\frac{-Q}{r^nu'}. 
\end{equation}
If $b_i\le\tau_i$, we apply Step 1. If $\tau_i<b_i$, then
$u\ge\beta$, $\omega>0$, $g_2\ge0$ on $(\tau_i,b_i]$.
Since $Q(\tau_i)>0$ and $v(\tau_i)=0$, before a first zero of $Q$, applying Lemma \ref{ODE} gives
\[
\begin{aligned}
 Q\ge0
 &\overset{\eqref{eq48}}{\Longrightarrow}v<0
 \Longrightarrow Q-\frac{Pv}{u}>0
 \overset{\eqref{eq45}}{\Longrightarrow} J>0\\
 &\Longrightarrow
 \begin{cases}
 T_2'>0,\quad T_2\ge T_2(\tau_i)>0,\\
 M=J+h_1(u)r^{n-1}v/u'>0
 \end{cases} \Longrightarrow Q=T_2+g_2M>0.
\end{aligned}
\]
Thus $Q$ cannot vanish and $v<0$ on $(\tau_i,b_i]$; $u'v>0$ gives
$Q_2>Q_1>Q>0$. Hence,
\begin{equation}\label{eq49}
 \begin{gathered}
Q,Q_1,Q_2,M,T_2>0\quad
 \text{on } (c_{i-1},\max\{b_i,\tau_i\}].
 \end{gathered}
\end{equation}
At $r= b_i$, or $r=\tau_i$, either $F(u)=0$ or $v=0$;
hence $B_0(r)=Q(r)>0$.

\textsf{Step 3.}
We prove $v<0$ on $(\tau_i,\bar b_i]$ and $Q_1,Q_2,Q_n>0$ on $[\tau_i,\bar b_i]$. Rewriting $Q_1$ gives
%$[\max\{b_i,\tau_i\},\bar b_i]$. Within this interval, $u'<0$, $F(u)\le0$, and $E>0$.
\begin{equation}\label{eq50}
 v'-\frac{u''}{u'}v=\frac{Q_1}{r^n u'}.
\end{equation}
%\rev{Before a first zero of $Q_1$, \eqref{eq50} gives $v<0$ for $r>\max\{b_i,\tau_i\}$; if $b_i\le\tau_i$, use $Q_1(\tau_i)>0$.}
If $\tau_i\le b_i$, we work on $[b_i,\bar b_i]$ ($v<0$ and $Q_1,Q_2,Q_n>0$ on $(\tau_i,b_i]$ by Step 2); if $\tau_i> b_i$, we work on $[\tau_i, \bar b_i]$ instead. Indeed, applying Lemma \ref{ODE} gives
\[
\begin{aligned}
 Q_1\ge0
 &\overset{\eqref{eq50}}{\Longrightarrow} v<0
 \Longrightarrow Q_n=Q_1+(n-1)r^{n-1}u'v>0\\
 &\Longrightarrow B_0'
 =-2F(u)\frac{Q_n}{r(u')^2}\ge0
 \Longrightarrow B_0\ge B_0(\max\{b_i,\tau_i\})>0\\
 &\Longrightarrow Q_1=B_0+2E\frac{r^{n-1}v}{u'}>0.
\end{aligned}
\]
Thus $Q_1$ cannot vanish and $v<0$ on $(\tau_i,\bar b_i]$; $u'v>0$ gives
$Q_n\ge Q_2>Q_1>0$. 
With $s=\max\{b_i,\tau_i\}$, strict increase of $B_0$ on $[s,\bar b_i]$ and Step~1 give
$Q(\bar b_i)=B_0(\bar b_i)>B_0(s)=Q(s)\ge Q(b_i)>0$.

%Hence
%\begin{equation}\label{eq51}
% v<0,\qquad Q_1,Q_2,Q_n>0
% \quad(\max\{b_i,\tau_i\}<r\le\bar b_i).
%\end{equation}
%Since $B_0$ strictly increases between the relevant levels,
%\begin{equation}\label{eq52}
% Q(\bar b_i)>Q(b_i)>0.
%\end{equation}
%If $b_i<\tau_i$, use also $Q(\tau_i)>Q(b_i)$, because $Q'>0$
%on $(b_i,\tau_i)$.

\textsf{Step 4.}
We prove $M(c_i)>0$, $v<0$, $Q,Q_1,Q_2,Q_n>0$ on $[\bar b_i,c_i]$.  Since $f(u)<0$ on $\rev{[\bar b_i,c_i)}$,
\[
 Q\ge0
 \overset{\eqref{eq48}}{\Longrightarrow}v<0
 \Longrightarrow Q'=2r^{n-1}f(u)v>0
 \Longrightarrow Q\ge Q(\bar b_i)>0.
\]
Hence, $Q>0$ and $v<0$ on this interval; $u'v>0$ gives
$Q_n\ge Q_2>Q_1>Q>0$.  
At $c_i$, $u'=0$ and continuity gives
$Q_n=Q_2=Q_1=Q=c_i^nf(u(c_i))v(c_i)\ge Q(\bar b_i)>0$, so $v(c_i)<0$.
%At $c_i$,
%\[
% c_i^n f(u(c_i))v(c_i)=Q(c_i)\ge Q(\bar b_i)>0
% \quad\Longrightarrow\quad v(c_i)<0.
%\]
%Thus $v$ has exactly one zero, and $Q,Q_1,Q_2>0$ on the return.

For $M(c_i)>0$, we use a shifted Wronskian $r^{n-1}\bigl(u'v-(u+b)v'\bigr)$ on $[\bar r_i,c_i]$.
On $(\bar r_i,c_i]$, since $u<-b$ and $v<0$ , (B4) then yields
\[
 \bigl[r^{n-1}\bigl(u'v-(u+b)v'\bigr)\bigr]'
 =r^{n-1}\bigl((u+b)f'(u)-f(u)\bigr)v>0.
\]
At $\bar r_i$, this Wronskian equals
$\bar r_i^{n-1}u'(\bar r_i)v(\bar r_i)>0$. Hence at $c_i$,
\[
 -c_i^{n-1}(u(c_i)+b)v'(c_i)>0
 \quad\Longrightarrow\quad v'(c_i)>0.
\]
This clearly implies
$
 M(c_i)=-c_i^{n-1}u(c_i)v'(c_i)>0.
$
\end{proof}
%\begin{remark}
%By imposing extra conditions on $f$, one can prove that $M(r)>0$ for all $r>c_0$. This stronger assertion is not required for the phase transition argument here, see also \cite{Tang}.
%\end{remark}

 The next comparison follows from Tang~\cite[Lemma~5.5]{Tang}. We streamline the proof below. 

\begin{lemma}\label{lem8}
For a complete phase satisfying the hypotheses of Lemma~\ref{lem7}, set
$\varphi=Q/(r^{n-1}|u'|)$ on $(c_{i-1},b_i]\cup [\bar{b}_i,c_i)$.
At the paired levels $u(r_\mu)=\mu$, $u(\bar r_\mu)=-\mu$,
\begin{equation}\label{eq54}
 \varphi(\bar r_\mu)>\varphi(r_\mu)
 \qquad(\beta\le\mu<|u(c_i)|).
\end{equation}
\end{lemma}
\begin{proof}
Energy dissipation gives $$|u(c_i)|<u(c_{i-1}), \qquad  |u'(\bar r_\mu)|<|u'(r_\mu)|,$$ and $\bar r_\mu$ and $r_\mu$ exist for $\beta\le\mu<|u(c_i)|$. Put
\[
 \psi=\frac{Q_2}{r^{n-1}|u'|^3}>0.
\]
Here both $\varphi$ and $\psi$ are positive by Lemma \ref{lem7}.
%We prove
%\begin{equation}\label{eq54}
% \varphi(\bar r_\mu)>\varphi(r_\mu)
% \qquad(\beta\le\mu<|u(c_i)|).
%\end{equation}
%Energy decrease gives
%\begin{equation}\label{eq55}
% |u'(\bar r_\mu)|<|u'(r_\mu)|.
%\end{equation}
From $E'=- {(n-1)(u')^2}/{r}$, we have
\[
 \bigl(r^{2(n-1)}E\bigr)'=2(n-1)r^{2n-3}F(u)<0 \quad \textit{on $[b_i,\bar b_i]$.}
\]
Since $F=0$ at both endpoints,
$\bar b_i^{n-1}|u'(\bar b_i)|<b_i^{n-1}|u'(b_i)|$.
Together with $Q(\bar b_i)>Q(b_i)>0$ by Lemma \ref{lem7}, this proves \eqref{eq54} at $\mu=\beta$.

Suppose now that $\varphi(\bar r_\mu)\ge\varphi(r_\mu)$.
If $r_\mu\le\tau_i$, then $Q_2(r_\mu)\le Q(r_\mu)$ and
$Q_2(\bar r_\mu)>Q(\bar r_\mu)$,
\[
 \psi(\bar r_\mu)
 >\frac{\varphi(\bar r_\mu)}{|u'(\bar r_\mu)|^2}
 \ge\frac{\varphi(r_\mu)}{|u'(\bar r_\mu)|^2}
 >\frac{\varphi(r_\mu)}{|u'(r_\mu)|^2}
 \ge\psi(r_\mu).
\]
If $r_\mu>\tau_i$, then $v/u'>0$ and \eqref{eq42} gives
\[
 \frac{v(\bar r_\mu)}{u'(\bar r_\mu)}
 >\frac{v(r_\mu)}{u'(r_\mu)}.
\]
By $|u'(\bar r_\mu)|<|u'(r_\mu)|$, we obtain
$|v(\bar r_\mu)|/|u'(\bar r_\mu)|^2
 >|v(r_\mu)|/|u'(r_\mu)|^2$.
The identity
\[
 \psi=\frac{\varphi}{|u'|^2}+\frac{2|v|}{|u'|^2}
 \qquad(u'v>0)
\]
yields $\psi(\bar r_\mu)>\psi(r_\mu)$.
In addition, \eqref{eq42} yields
\[
 \frac{d}{d\mu}\bigl(\varphi(\bar r_\mu)-\varphi(r_\mu)\bigr)
 =f(\mu)\bigl(\psi(\bar r_\mu)-\psi(r_\mu)\bigr)>0
\]
whenever $\psi(\bar r_\mu)-\psi(r_\mu)>0$. The conclusion follows from a simple continuity argument.
\end{proof}

The treatment of the next lemma differs from Tang \cite{Tang} in two aspects: first, we find a new monotone quantity $-r^{n-1}uv/u'$ on $[b_i,\tau_i]$; second, a straightforward integration by parts greatly reduces the residual case analysis (Section 5.4 in \cite{Tang}).

\begin{lemma}[A weighted integral estimate]\label{lem9}
Under the hypotheses of Lemma~\ref{lem7}, if $b_i<\tau_i$, then
for every $a\ge0$,
\begin{equation}\label{eq56}
 \int_{b_i}^{\tau_i}
 \bigl(ah_1(u)-2F(u)\bigr)\frac{Q_n}{r(u')^2}\,dr>0.
\end{equation}
\end{lemma}
\begin{proof}
For $n=2$, the integrand is positive in the interior because $Q_n=Q_2>0$ and $F(u)<0$ there. Assume henceforth $n\ge3$.
For $b_i\le r<\tau_i$, Lemma \ref{lem14} yields
\[
 b<u\le\beta,\qquad u'<0,\qquad v>0,\qquad v'<0.
\]
At $\tau_i$, $v=0$, $u>b$, and $u',v'<0$.
Put $Y=-r^{n-1}v/u'\ge 0$, we shall prove that $Y(r)u(r)$ is strictly decreasing on $[b_i,\tau_i]$ and 
\begin{equation}\label{ibp0}
 0=Y(\tau_i)u(\tau_i)\le Y(r) u(r) <Y(b_i) \beta, 
 \qquad   \forall r\in (b_i,\tau_i].
\end{equation}
Indeed,
\begin{equation}\label{eq57}
 (Yu)'=\frac{n-2-\omega}{r}Yu
       -\frac{uQ_2}{r(u')^2}<0.
\end{equation}
Here $Q_2>0$ on $[b_i,\tau_i]$ by Lemma~\ref{lem7}~(Step 1); $\omega(r)>n-2$ on $[b_i,\tau_i]$ follows from $\omega'>0$ and
\[
 0<P(b_i)=b_i^{n-1}|u(b_i)u'(b_i)|
                  \bigl(\omega(b_i)-(n-2)\bigr)
\]
gives $\omega(b_i)>n-2$.  

Since $B_0'=-2F(u)  {Q_n}/(r(u')^2)$ and  $Q'>0$ on $[b_i,\tau_i)$  by Lemma \ref{lem7}~(Step 1), we have
\begin{align}\label{ibp1}
 \int_{b_i}^{\tau_i} -2F(u) \frac{Q_n}{r(u')^2}\,dr
 =B_0(\tau_i)-B_0(b_i)=Q(\tau_i)-Q(b_i)>0.
\end{align}
Together with $Y'=-Q_n/(r(u')^2)$ and  integration by parts,  \eqref{ibp0} and $h_1'>0$ yield
\begin{align*}
 \int_{b_i}^{\tau_i}h_1(u)\frac{Q_n}{r(u')^2}\,dr
 &=-\int_{b_i}^{\tau_i}h_1(u)Y'\,dr =h_1(\beta)Y(b_i)
       -\int_{b_i}^{\tau_i}h_1'(u)(-u')Y\,dr\\
 &>Y(b_i)\left[
       h_1(\beta)-\beta\int_{u(\tau_i)}^\beta\frac{h_1'(s)}s\,ds
                         \right]\\
 &=Y(b_i)\left[
       \beta f(u(\tau_i))+\beta\int_{u(\tau_i)}^\beta\frac{f(s)}s\,ds
                         \right]>0.
\end{align*}
Here $h_1(\beta)=\beta f(\beta)-2F(\beta)=\beta f(\beta)$, $h_1'(s)/s=f'(s)-f(s)/s$ and $f(s)>0$ on $[u(\tau_i), \beta]$. This and \eqref{ibp1} then complete the proof of this lemma.
\end{proof}

%Here $Q'(\tau_i)=0$; the strict increase of $Q$ follows from
%$Q'>0$ on $[b_i,\tau_i)$.

%\rev{The returning-minimum argument follows Tang~\cite[Lemma~5.6]{Tang},
%with Lemma~\ref{lem9} supplying the generalized weight.}

Finally, we can regain the positivity of $T_2$ at the next critical point.
\begin{lemma} \label{lem10}
For a complete phase satisfying the hypotheses of Lemma~\ref{lem7},
then $T_2(c_i)>0$.
\end{lemma}
\begin{proof}
On $(\bar b_i,c_i)$, $Q_n>0$, so (recall $Q- Pv/u=\omega J$)
\[
 J'=-h_1(u)\frac{Q_n}{r(u')^2}<0.
\]
Since $g_2'(u)u'>0$, $T_2'=-g_2'(u)u'J$ changes sign at most
once. From \eqref{eq45}, we also have 
\[
 T_2'(c_i)=g_2'(u(c_i))h_1(u(c_i))c_i^{n-1}v(c_i)>0.
\]
As $T_2(\bar b_i)=Q(\bar b_i)>0$, only a possible interior minimum
$\bar t_i$ needs further consideration. At such a minimum, $J(\bar t_i)=0$
and $J>0$ on $(\bar b_i,\bar t_i)$.
Put $U=|u(\bar t_i)|>\beta$, and let $t_i\in(c_{i-1},b_i)$
be the unique radius with $u(t_i)=U$. Equation~\eqref{eq49} gives
$T_2(t_i)>0$.

Set $a_i=g_2(U)>0$ and $H_{a_i}(s)=a_i h_1(s)-2F(s)$ which vanishes at $0,\pm U$ and satisfies
\begin{equation}\label{eq58}
 H_{a_i}(s)>0\qquad(0<|s|<U).
\end{equation}
Indeed, for $0<|s|\le\beta$, use $F\le0$, $h_1\ge0$, and
$h_1(\beta)>0$; for $|s|>\beta$, use
$H_{a_i}=h_1(g_2(U)-g_2)$ and Lemma~\ref{lem13}(iv).
Since $B_{a_i}'(r)=H_{a_i}(u) {Q_n}/(r(u')^2)$, we have
 \begin{align}\label{eq59}
 T_2(\bar t_i)-T_2(t_i)
 &= B_{a_i}(\bar t_i)-B_{a_i}(t_i)=\int_{t_i}^{\bar t_i}H_{a_i}(u)\frac{Q_n}{r(u')^2}\,dr.
\end{align}

If $n=2$, Lemma~\ref{lem7} gives $Q_n=Q_2>0$ throughout $(c_{i-1},c_i)$. Hence \eqref{eq58} makes the integral in \eqref{eq59} strictly positive, so $T_2(\bar t_i)>T_2(t_i)>0$ and $T_2(c_i)>0$. This completes the planar case without either pairing or the weighted estimate. In the following, $n\ge3$.

\textsf{Case: $b_i\le \tau_i$.} We rewrite
$$
  T_2(\bar t_i)-T_2(t_i)=\int_{[t_i,b_i]\cup [\bar b_i, \bar t_i]} H_{a_i}(u)\frac{Q_n}{r(u')^2}\,dr +\int_{[b_i,\bar b_i]}H_{a_i}(u)\frac{Q_n}{r(u')^2}\,dr. 
$$
The integration over $[b_i,\bar b_i]$ is positive by Lemma~\ref{lem9}
 and $Q_n(r)>0$ for $r\ge \tau_i$. While  changing variables to $\mu=|u|$ gives
\[
 \begin{aligned}
 \int_{[t_i,b_i]\cup [\bar b_i, \bar t_i]} H_{a_i}(u)\frac{Q_n}{r(u')^2}\,dr=\int_\beta^U H_{a_i}(\mu)
       \bigl(K(r_\mu)+K(\bar r_\mu)\bigr)\,d\mu,
 \end{aligned}
\]
where   $K=Q_n/(r|u'|^3)$. In view of \eqref{eq58}, it remains to show
\begin{equation}\label{eq60}
 K( r_\mu)+K(\bar r_\mu)>0\qquad(\beta<\mu<U).
\end{equation}
Since $u'<0$ and $Q_n=Q+nr^{n-1}u'v>nr^{n-1}u'v$ by Lemma \ref{lem7}, we have
\begin{equation}\label{eq61}
 \begin{aligned}
 K(r_\mu) >-n r_\mu^{n-2}
                  \frac{|v(r_\mu)|}{|u'(r_\mu)|^2},\qquad
 K(\bar r_\mu) >n\bar r_\mu^{n-2}
                  \frac{|v(\bar r_\mu)|}{|u'(\bar r_\mu)|^2}.
 \end{aligned}
\end{equation}
 Recall that $J>0$ on $(\bar b_i,\bar t_i)$ and  $J>0$ on $(c_{i-1},\max\{b_i,\tau_i\}]$ by Steps 1, 2 of Lemma \ref{lem7} , \eqref{eq45} and definition of $\varphi$ then yield
\[
 |v(r_\mu)|<\frac{\mu Q(r_\mu)}{P(r_\mu)}=\frac{\mu r_{\mu}^{n-1}\varphi |u'|}{P},\qquad
 |v(\bar r_\mu)|>\frac{\mu Q(\bar r_\mu)}{P(\bar r_\mu)}=\frac{\mu \bar r_{\mu}^{n-1}\varphi |u'|}{P}.
\]
This together with \eqref{eq61} implies
\[
 K( r_\mu)+K(\bar r_\mu)>-n\mu   r_{\mu}^{n-3}\frac{\varphi}{|u'|}\frac{ r_{\mu}^n}{P}+n\mu \bar r_{\mu}^{n-3}\frac{\varphi}{|u'|}\frac{\bar r_{\mu}^n}{P}>0,
\]
where the lase inequality follows from $n\ge3$, \eqref{eq54},  $|u'(\bar r_{\mu})|<|u'(r_{\mu})|$, and the strict decrease
of $P/r^n$. Thus, \eqref{eq60} holds true.
Therefore,
$T_2(\bar t_i)>T_2(t_i)>0$. Consequently,
$
 T_2(c_i)>0.
$

\textsf{Case: $b_i> \tau_i$.} If $t_i\ge \tau_i$, then $Q_n(r)>0$ on $[t_i,\bar t_i]$, clearly $T_2(\bar t_i)>T_2(t_i)>0$ and $T_2(c_i)>0$ follows. It remains to consider $t_i<\tau_i$. We rewrite
$$
  T_2(\bar t_i)-T_2(t_i)=\int_{[t_i,\tau_i]\cup [\bar \tau_i, \bar t_i]} H_{a_i}(u)\frac{Q_n}{r(u')^2}\,dr +\int_{[\tau_i,\bar \tau_i]}H_{a_i}(u)\frac{Q_n}{r(u')^2}\,dr. 
$$
The rest of the proof is similar to the   case $b_i\le \tau_i$ and is thus omitted.
\end{proof}

\begin{proof}[Proof of Proposition~\ref{prop2}]
For each phase  $[c_{i-1},c_i]$, Lemmas~\ref{lem7} and \ref{lem10} give
$$Q(c_i),M(c_i),T_2(c_i)>0.$$
Each phase $[c_{i-1},c_i]$ contains exactly one zero $\tau_i$ of the variation $v$ before $r_i$($|u(r_i)|=b$). At each simple zero $z_j$ of $u$,
\[
 u'(z_j)v(z_j)>0,\qquad
 z_j'(\alpha)=-\frac{v(z_j(\alpha),\alpha)}
                    {u'(z_j(\alpha),\alpha)}<0.
\]
The same argument gives another zero 
$\tau_{k+1}\in(c_k,r_{k+1})$ of the variation $v$, with $uv<0$ and
$u'v>0$ after $\tau_{k+1}$. For $s=\max\{b_{k+1},\tau_{k+1}\}$ and $s<r<R$, we have
\[
 Q_1(r),Q_n(r)>0,\qquad
 B_0'(r)=-2F(u)\frac{Q_n}{r(u')^2}>0,
 \qquad B_0(r)\ge B_0(s)>0.
\]
Indeed, $|u|<\beta$ there, so $F(u)<0$. The proof of this proposition is complete.
\end{proof}

We use Proposition~\ref{prop2} at fixed interior radii. This finite radius case does not occur in \cite{Tang}.
\begin{lemma} 
\label{lem:39}
Let $u(r,\alpha_*)$ be a bound state with endpoint $R$, and let
$v=\partial_\alpha u(\cdot,\alpha_*)$.
For the last nodal interval, we may replace $(u,v)$ by $(-u,-v)$ if necessary so that, for some $r_0\in(0,R)$ and $\delta_0>0$, the following holds on $(r_0,R)$:
\begin{equation}\label{eq64}
 v<0,
 \qquad
 B_0(r):=Q
       -2F(u)\frac{r^{n-1}v}{u'}\ge\delta_0>0.
\end{equation}
Then
\begin{equation}\label{eq65}
 v(r)\to-\infty\quad(r\uparrow R),
 \qquad v'(r)<0\quad\text{eventually}.
\end{equation}
\end{lemma}

\begin{proof}
\textsf{Case $R<\infty$:} near $R$, $f'(u)<0$ and
\begin{equation}\label{eq66}
 (r^{n-1}v')'=-r^{n-1}f'(u)v<0.
\end{equation}
Thus $v$ is eventually monotone. Suppose $v$ is bounded.
If $R<\infty$, \eqref{eq28} and \eqref{eq66} give
$$
 |v'(r)|\le C+C\int_{r_0}^r(R-s)^{-2}\,ds
 =O((R-r)^{-1}).
$$
Recall in Lemma \ref{lm:rate} that $\gamma>2$, we obtain
$$
 \begin{aligned}
 &r^nu'v',\ r^nf(u)v=O((R-r)^{\gamma-2})=o(1),\\
 &r^{n-1}u'v,\ \frac{r^{n-1}F(u)v}{u'}=O((R-r)^{\gamma-1})=o(1).
 \end{aligned}
$$
Hence $B_0\to0$ as $r\to R$, contradicting \eqref{eq64}. Thus, $v$ eventually decreases to $-\infty$.

\textsf{Case $R=\infty$:} boundedness of $f'(u)$ and \eqref{eq66} give
$v'=O(r)$; Lemma \ref{lm:rate} also implies $B_0\to0$.
Thus,  $v$ eventually decreases to $-\infty$.
\end{proof}

Following the classical approach of McLeod \cite{McLeod}, we derive the following lemma concerning the jump property of the number of simple zeros associated with a bound state.
\begin{lemma} 
\label{lem:top}
Let $u(\cdot,\alpha_*)$ be a bound state with exactly $k$ simple zeros and endpoint $R$. Assume \eqref{eq65}, and suppose that for every fixed $\rho<R$, the map $\alpha\mapsto u(\cdot,\alpha)$ is $C^1$ into $C^1([0,\rho])$. Then some $\eta>0$ satisfies:
\begin{enumerate}
\item For $\alpha_*<\alpha<\alpha_*+\eta$, the solution $u(\cdot,\alpha)$
has at least $k+1$ simple zeros. If $R<\infty$, its first new zero
lies strictly before the endpoint $R$.
\item For $\alpha_*-\eta<\alpha<\alpha_*$, the solution $u(\cdot,\alpha)$
has exactly $k$ simple zeros and subsequently has negative energy;
it is not a bound state.
\end{enumerate}
%No support-radius function $R(\alpha)$ is assumed.
\end{lemma}
 
 \begin{proof} 
We first choose small $\delta>0$ such that $f',f,F<0$ on $(0,\delta]$.
By Proposition \ref{prop2}(ii), we know $B_0(r)>\delta_0>0$ for some $\delta_0>0$. By reflecting $(u,v)$ to $(-u,-v)$ if necessary and Lemma \ref{lem:39}, we can choose $r_0<R$ beyond the $k$ simple zeros such that for $r\ge r_0$,
\begin{equation}\label{eq68}
0<u(r):= u(r,\alpha_*)<\delta,\qquad
u'(r)<0,\qquad v(r)<0,\qquad v'(r)<0.
\end{equation}
Set $u = u(\cdot,\alpha_*)$, $u_\alpha = u(\cdot,\alpha)$, and 
$W = u_\alpha - u$. The difference $W$ satisfies
\begin{equation}\label{eq_W}
W'' + \frac{n-1}{r}W' + c(r)W = 0, \quad \text{where } c(r) = \frac{f(u_\alpha)-f(u)}{u_\alpha-u}.
\end{equation}
Since $f'<0$, we have $c(r) < 0$ as long as $u_\alpha$ and $u$ stay in $(0,\delta)$.

By $C^1$ dependence, for $\alpha$ close to $\alpha_*$,
$$
W(r_0) = (\alpha-\alpha_*)v(r_0) + o(|\alpha-\alpha_*|), \quad W'(r_0) = (\alpha-\alpha_*)v'(r_0) + o(|\alpha-\alpha_*|).
$$

\textsf{Case $\alpha > \alpha_*$.} 
Since $v(r_0) < 0$ and $v'(r_0) < 0$, we get $W(r_0) < 0$ and $W'(r_0) < 0$.
Assume otherwise that $u_\alpha$ does not have a new zero after $r_0$. Then $u_\alpha >0$ for all $r > r_0$ and $u_\alpha$ either decays to $0$ or oscillates about $b$ without crossing $0$. Thus, $W$ must attain a negative local minimum at some $r_* > r_0$.
At $r_*$,  $W'(r_*) = 0$ and $W''(r_*) \ge 0$.
However, \eqref{eq_W} yields
$$
W''(r_*) = -c(r_*)W(r_*) < 0,
$$
since $c(r_*) < 0$ and $W(r_*) < 0$. This contradiction shows that $u_\alpha$ must have a new zero(simple by energy dissipation). Hence $u_\alpha$ has at least $k+1$ simple zeros.

\textsf{Case $\alpha < \alpha_*$.}
Now $W(r_0) > 0$ and $W'(r_0) > 0$. Applying the same extremum argument to a positive local maximum of $W$ shows that $u_\alpha$ must possess a  critical point $r_\alpha > r_0$. At $r_\alpha$, we have $u_\alpha(r_\alpha) < \delta$ and $u_\alpha'(r_\alpha) = 0$, so the energy satisfies
$$
E (r_\alpha) = F(u_\alpha(r_\alpha)) < 0.
$$
 A further zero after $r_\alpha$ would give $E (r_\alpha) \ge 0$, and decay to zero would give $E  \to 0$. This, however, contradicts the energy dissipation. Thus $u_\alpha$ has exactly $k$ simple zeros and is not a bound state.
%\rev{When $n=2$, the coefficient $(n-1)/r$ in \eqref{eq_W} becomes $1/r$, and the drift term still vanishes at critical points of $W$. Hence both cases are treated exactly as above.}
\end{proof}
%\begin{remark}\label{eq71}
%The comparison uses the fixed-radius signs \eqref{eq68}. For compact
%states, $R$ bounds the new zero or positive minimum without matching
%neighboring support radii. For $\theta=1$, no tail coefficient is needed.
%\end{remark}

%\subsection{Ordering of the initial values}
%\label{sec10}
%For $j\ge1$, let $\mathcal N_j$ be the open set of initial values whose
%solutions have at least $j$ simple zeros, and $z_j(\alpha)$
%their $j$th zero. 
%Proposition~\ref{prop2}  gives
%\[
% u'(z_j,\alpha)v(z_j,\alpha)>0,
% \qquad
% z_j'(\alpha)=-\frac{v(z_j,\alpha)}{u'(z_j,\alpha)}<0.
%\]

%\begin{lemma}\label{lm:per}
%Every nonempty $\mathcal N_j$ is an upper interval $(a_j,\infty)$.
%\end{lemma}

\section{Completion of Theorems A and B}
\label{sec11}

%\subsection{Existence under the common subcritical assumptions}
%\label{sec12}

In this section, we complete the proof of Theorems A and B. We first recall the existence result by Cort\'azar,  Garc\'ia-Huidobro and   Yarur \cite{CGY}. By Lemma~\ref{lem1}, the result also holds under conditions
(A1)--(A6) when $\ell<p_{\mathrm c}(n)$.
\begin{proposition}[\cite{CGY}]
\label{prop3}
Assume conditions (B1)--(B6). For every integer $k\ge0$, there exists a
normalized radial bound state with exactly $k$ simple zeros.
\end{proposition}

\begin{proof}[Proof of Theorem A]
Lemma~\ref{lem1} gives $\ell\in[1,\infty)$. If
$\ell<p_{\mathrm c}(n)$, it also gives (B1)--(B6) with
$\theta=1$ and $c=-f'(0)$. Propositions~\ref{prop1} and~\ref{prop3}
yield exactly one state for each $k\ge0$. The  uniqueness of ODE excludes
a finite double zero.  The decay rate follows from Lemma~\ref{lm:rate}.

Suppose now $n\ge3\text{ and }\ell\ge p_{\mathrm c}(n)$.  Let $u \in H^1_{rad}(\mathbb{R}^n)$ solve $\Delta u + f(u) = 0$. Multiplying by $u$ and by $x \cdot \nabla u$, integrating by parts over $\mathbb{R}^n$, and combining the resulting identities yields:
$$
\int_{\mathbb{R}^n} G(u) dx = 0, \quad \text{where} \quad G(s) := \frac{n-2}{2} s f(s) - n F(s).
$$
We show $G(s) \ge 0$ everywhere, and $G(s) > 0$ for $|s| \ge b$. Then $u(r)\equiv 0$.

Indeed, differentiating $G$ gives $G'(s) = \frac{n-2}{2} f(s) [\sigma(s) - \frac{n+2}{n-2}]$, and recall $\sigma(s)=s f'(s)/f(s)$. 
 For $s > b$, $f(s) > 0$ and by (A6), $\sigma(s)$ is decreasing so $\sigma(s) > \ell \ge \frac{n+2}{n-2}$. Thus $G'(s) > 0$. Since $f(s) < 0$ on $(0, b)$, we have $F(b) < 0$, so $G(b) = -nF(b) > 0$. Thus, $G(s) > 0$ for all $s \ge b$. 
 For $0 < s < b$, $f(s) < 0$ and $G(0)=0$. By (A6), $G'$ changes sign at most once (from positive to negative), so $G(s) \ge  0$ for all $s\in (0,b)$. As $f$ is odd (hence $G$ is even), $G(s) \ge 0$ globally with $G(s)>0$ for $|s| \ge b$. 
\end{proof}

\begin{proof}[Proof of Theorem B]
Propositions~\ref{prop1} and~\ref{prop3} give exactly one state
for each $k\ge0$. If $\theta=1$, (B2) gives $f\in C^1$ at zero
with $f'(0)=-c$, so local uniqueness excludes a finite double zero.
Lemma~\ref{lm:rate} gives
\[
 |u|+|u'|=O(e^{-\kappa r})\qquad(0<\kappa<\sqrt c).
\]
If $0<\theta<1$, the same lemma gives a finite endpoint $R$ and,
with $\gamma=2/(1-\theta)>2$,
\[
 |u|=O((R-r)^\gamma),\qquad
 |u'|=O((R-r)^{\gamma-1}).
\]
Lemma~\ref{lm:rate} gives the logarithmic decay rate and vanishing
order near   $R$.
%These bounds give $ u(|x|)\in H^1(\R^n)$, with zero extension for $r\ge R$ when $R<\infty$.
%For $r>0$, continuity of $f$ gives $u\in C^2$, including at
%simple zeros. At the origin, the flux identity yields
%\[
% \frac{u'}r\to-\frac{f(\alpha)}n,
% \qquad u''\to-\frac{f(\alpha)}n.
%\]
%Consequently,
%\[
% \partial_i\partial_jU
% =\left(u''-\frac{u'}r\right)\frac{x_ix_j}{r^2}
%       +\frac{u'}r\delta_{ij}
% \to-\frac{f(\alpha)}n\delta_{ij}.
%\]
%At a finite endpoint, $u,u'\to0$ and the equation gives $u''\to0$,
%so the Hessian matches the zero extension. Hence $U\in C^2(\R^n)$.
\end{proof}

\begin{proof}[Proof of Corollary~\ref{cor3}] The existence of each $\alpha_k$ is guaranteed by \cite{CGY} and Proposition~\ref{2p10} shows that each solution has finitely many zeros. This proves
the nodal classification.
By the \textsf{nondecreasing} and \textsf{jumping} properties of $\mathcal{N}(\alpha)$, the initial value $\alpha_k$ associated with the $k$-node bound state is
strictly increasing and Lemma~\ref{lem6} gives $\alpha_k>a_*$.
Lemma~\ref{lem:Ni} gives the limits,
oscillation, and positive infimum for the solutions  $u(\cdot ,\alpha)$ with $\alpha \in(\alpha_k,\alpha_{k+1})$. The remaining arguments are contained in Proposition \ref{2p10}.
\end{proof}

\subsection*{Acknowledgments}
We are grateful to Prof. Dong Li for insightful discussions  since 2024.  K. Yang was supported by  the Jiangsu Scientific Research Center of Applied Mathematics under grant BK20233002, NSFC grant 12671287 and 12626206, and NSF of Jiangsu (China) grant BK20262124. 
\subsection*{Declaration of AI Use}
The authors used MiniMax and DeepSeek for language editing of earlier handwritten and blackboard drafts, generating figures and tables, and formatting several relevant references.


\begin{thebibliography}{99}
\raggedright

\bibitem{AWY}
W. Ao, J. Wei and W. Yao,
\emph{Uniqueness and nondegeneracy of sign-changing radial solutions to an almost critical elliptic problem},
Adv. Differential Equations \textbf{21} (2016), 1049--1084.

\bibitem{BLP81}
H. Berestycki, P.-L. Lions and L. A. Peletier,
\emph{An ODE approach to the existence of positive solutions for semilinear problems in $\R^n$},
Indiana Univ. Math. J. \textbf{30} (1981), no. 1, 141--157.
 

\bibitem{BL1}
H. Berestycki and P.-L. Lions,
\emph{Nonlinear scalar field equations I. Existence of a ground state},
Arch. Rational Mech. Anal. \textbf{82} (1983), 313--345.

\bibitem{BL2}
H. Berestycki and P.-L. Lions,
\emph{Nonlinear scalar field equations II. Existence of infinitely many solutions},
Arch. Rational Mech. Anal. \textbf{82} (1983), 347--375.

\bibitem{ChenLin91}
C.-C. Chen and C.-S. Lin,
\emph{Uniqueness of the ground state solutions of $\Delta u+f(u)=0$ in $\R^n$, $n\ge3$},
Comm. Partial Differential Equations \textbf{16} (1991), no. 8--9, 1549--1572.
 

\bibitem{CW}
W. Chen and Z. Wang,
\emph{Uniqueness of prescribed-node radial bound states for a zero-mass double-power equation},
arXiv:2610.15405v1 (2026).

\bibitem{ClemonsJones93}
C. B. Clemons and C. K. R. T. Jones,
\emph{A geometric proof of the Kwong--McLeod uniqueness result},
SIAM J. Math. Anal. \textbf{24} (1993), no. 2, 436--443.
 

%\bibitem{CL55}
%E. A. Coddington and N. Levinson,
%\emph{Theory of Ordinary Differential Equations},
%McGraw-Hill, New York--Toronto--London, 1955.

\bibitem{Coffman}
C. V. Coffman,
\emph{Uniqueness of the ground state solution for $\Delta u-u+u^3=0$ and a variational characterization of other solutions},
Arch. Rational Mech. Anal. \textbf{46} (1972), 81--95.
 

\bibitem{CLS}
A. Cohen, Z. Li and W. Schlag,
\emph{Uniqueness of excited states to $-\Delta u+u-u^3=0$ in three dimensions},
Anal. PDE \textbf{17} (2024), 1887--1906.

\bibitem{CEF}
C. Cort\'azar, M. Elgueta and P. Felmer,
\emph{Uniqueness of positive solutions of $\Delta u+f(u)=0$ in $\R^N$, $N\ge3$},
Arch. Rational Mech. Anal. \textbf{142} (1998), 127--141.

\bibitem{CGH}
C. Cort\'azar, M. Garc\'ia-Huidobro and P. Herreros,
\emph{Multiplicity results for sign changing bound state solutions of a semilinear equation},
J. Differential Equations \textbf{259} (2015), 7108--7134.
 

\bibitem{CGY11}
C. Cort\'azar, M. Garc\'ia-Huidobro and C. S. Yarur,
\emph{On the uniqueness of sign changing bound state solutions of a semilinear equation},
Ann. Inst. H. Poincar\'e Anal. Non Lin\'eaire \textbf{28} (2011), 599--621.
 

\bibitem{CGY}
C. Cort\'azar, M. Garc\'ia-Huidobro and C. S. Yarur,
\emph{On the existence of sign changing bound state solutions of a quasilinear equation},
J. Differential Equations \textbf{254} (2013), 2603--2625.


\bibitem{DDG}
J. D\'avila, M. del Pino and I. Guerra,
\emph{Non-uniqueness of positive ground states of non-linear Schr\"odinger equations},
Proc. Lond. Math. Soc. (3) \textbf{106} (2013), no. 2, 318--344.
 

\bibitem{DPD02}
M. del Pino and J. Dolbeault,
\emph{Best constants for Gagliardo--Nirenberg inequalities and applications to nonlinear diffusions},
J. Math. Pures Appl. (9) \textbf{81} (2002), no.~9, 847--875.
 

\bibitem{DGM}
J. Dolbeault, M. Garc\'ia-Huidobro and R. Man\'asevich,
\emph{Qualitative properties and existence of sign changing solutions with compact support for an equation with a $p$-Laplace operator},
Adv. Nonlinear Stud. \textbf{13} (2013), no. 1, 149--178.
 

\bibitem{ErbeTang97}
L. Erbe and M. Tang,
\emph{Uniqueness theorems for positive radial solutions of quasilinear elliptic equations in a ball},
J. Differential Equations \textbf{138} (1997), no. 2, 351--379.
 

\bibitem{FLS96}
B. Franchi, E. Lanconelli and J. Serrin,
\emph{Existence and uniqueness of nonnegative solutions of quasilinear equations in $\R^n$},
Adv. Math. \textbf{118} (1996), no. 2, 177--243.
 

\bibitem{FL13}
R. L. Frank and E. Lenzmann,
\emph{Uniqueness of non-linear ground states for fractional Laplacians in $\R$},
Acta Math. \textbf{210} (2013), no. 2, 261--318.
 

\bibitem{FLS16}
R. L. Frank, E. Lenzmann and L. Silvestre,
\emph{Uniqueness of radial solutions for the fractional Laplacian},
Comm. Pure Appl. Math. \textbf{69} (2016), no. 9, 1671--1726.
 

\bibitem{GNN}
B. Gidas, W.-M. Ni and L. Nirenberg,
\emph{Symmetry of positive solutions of nonlinear elliptic equations in $\R^n$},
in L. Nachbin (ed.), \emph{Mathematical Analysis and Applications, Part A},
Adv. in Math. Suppl. Stud., vol. 7A, Academic Press, New York--London,
1981, pp. 369--402.

 

\bibitem{Herreros}
P. Herreros,
\emph{A new approach to the study of radial bound state solutions to elliptic semilinear equations},
J. Differential Equations \textbf{402} (2024), 400--421.
 

\bibitem{JK}
C. Jones and T. K\"upper,
\emph{On the infinitely many solutions of a semilinear elliptic equation},
SIAM J. Math. Anal. \textbf{17} (1986), 803--835.

 
 

\bibitem{Kwong}
M. K. Kwong,
\emph{Uniqueness of positive solutions of $\Delta u-u+u^p=0$ in $\R^n$},
Arch. Rational Mech. Anal. \textbf{105} (1989), 243--266.
 

\bibitem{KL}
M. K. Kwong and Y. Li,
\emph{Uniqueness of radial solutions of semilinear elliptic equations},
Trans. Amer. Math. Soc. \textbf{333} (1992), 339--363.

\bibitem{KZ91}
M. K. Kwong and L. Zhang,
\emph{Uniqueness of the positive solution of $\Delta u+f(u)=0$ in an annulus},
Differential Integral Equations \textbf{4} (1991), no. 3, 583--599.
 

\bibitem{LN20}
M. Lewin and S. Rota Nodari,
\emph{The double-power nonlinear Schr\"odinger equation and its generalizations: uniqueness, non-degeneracy and applications},
Calc. Var. Partial Differential Equations \textbf{59} (2020), no. 6,
article 197.
 


\bibitem{LSZ}
T. Liu, X. Sun and W. Zou,
\emph{Uniqueness of bound states to the logarithmic Schr\"{o}dinger equation},
arXiv:2606.19077 (2026).

\bibitem{McLeod}
K. McLeod,
\emph{Uniqueness of positive radial solutions of $\Delta u+f(u)=0$ in $\R^n$. II},
Trans. Amer. Math. Soc. \textbf{339} (1993), 495--505.

\bibitem{MS81}
K. McLeod and J. Serrin,
\emph{Uniqueness of solutions of semilinear Poisson equations},
Proc. Natl. Acad. Sci. USA \textbf{78} (1981), 6592--6595.

\bibitem{MS87}
K. McLeod and J. Serrin,
\emph{Uniqueness of positive radial solutions of $\Delta u+f(u)=0$ in $\R^n$},
Arch. Rational Mech. Anal. \textbf{99} (1987), 115--145.
 

\bibitem{MTW}
K. McLeod, W. C. Troy and F. B. Weissler,
\emph{Radial solutions of $\Delta u+f(u)=0$ with prescribed numbers of zeros},
J. Differential Equations \textbf{83} (1990), 368--378.

\bibitem{MNN}
D. Mukherjee, P. T. Nam and P.-T. Nguyen,
\emph{Uniqueness of ground state and minimal-mass blow-up solutions for focusing NLS with Hardy potential},
J. Funct. Anal. \textbf{281} (2021), no. 5, 109092.
 

\bibitem{Nehari61}
Z. Nehari,
\emph{Characteristic values associated with a class of nonlinear second-order differential equations},
Acta Math. \textbf{105} (1961), 141--175.
 



\bibitem{Ni82}
W.-M. Ni, \emph{On the positive radial solutions of some semilinear elliptic equations on \(\mathbb R^n\)},  {Appl. Math. Optim.} \textbf{9}(1982), 373--380 .

\bibitem{Ni83}
W.-M. Ni,
\emph{Uniqueness of solutions of nonlinear Dirichlet problems},
J. Differ. Equ. \textbf{50} (1983), no. 2, 289--304.
 

\bibitem{NiNussbaum85}
W.-M. Ni and R. D. Nussbaum,
\emph{Uniqueness and nonuniqueness for positive radial solutions of $\Delta u+f(u,r)=0$},
Comm. Pure Appl. Math. \textbf{38} (1985), no. 1, 67--108.
 

\bibitem{OuyangShi99}
T. Ouyang and J. Shi,
\emph{Exact multiplicity of positive solutions for a class of semilinear problem. II},
J. Differential Equations \textbf{158} (1999), no. 1, 94--151.
 

\bibitem{PS83}
L. A. Peletier and J. Serrin,
\emph{Uniqueness of positive solutions of semilinear equations in $\R^n$},
Arch. Rational Mech. Anal. \textbf{81} (1983), 181--197.

\bibitem{PS86}
L. A. Peletier and J. Serrin,
\emph{Uniqueness of non-negative solutions of semilinear equations in $\R^n$},
J. Differential Equations \textbf{61} (1986), 380--397.

\bibitem{Pohozaev}
S. I. Pohozaev,
\emph{Eigenfunctions of the equation $\Delta u+\lambda f(u)=0$},
Soviet Math. Dokl. \textbf{6} (1965), 1408--1411.

\bibitem{PucciSerrin98}
P. Pucci and J. Serrin,
\emph{Uniqueness of ground states for quasilinear elliptic operators},
Indiana Univ. Math. J. \textbf{47} (1998), no. 2, 501--528.
 

\bibitem{Ryder67}
G. H. Ryder,
\emph{Boundary value problems for a class of nonlinear differential equations},
Pacific J. Math. \textbf{22} (1967), 477--503.
 
 

\bibitem{LY26a}
D. Li and K. Yang,
\emph{On the gap property of a linearized NLS operator},
Adv. Math. \textbf{492} (2026), article 110904.
 

\bibitem{LY26b}
D. Li and K. Yang,
\emph{The linearized cubic NLS has no embedded eigenvalue},
Invent. Math. \textbf{245} (2026), 879--975.
 

\bibitem{schlag2009}
W. Schlag,
\emph{Stable manifolds for an orbitally unstable nonlinear Schr\"odinger equation},
Ann. of Math. (2) \textbf{169} (2009), 139--227.
 



\bibitem{ST00}
J. Serrin and M.  Tang,
\emph{Uniqueness of ground states for quasilinear elliptic equations},
Indiana Univ. Math. J. \textbf{49} (2000), 897--923.
 

\bibitem{SZ}
L. Song and W. Zou,
\emph{Uniqueness of positive solutions of double-power nonlinear stationary Schr\"{o}dinger equations},
arXiv:2609.15882 (2026).


\bibitem{Strauss}
W. A. Strauss,
\emph{Existence of solitary waves in higher dimensions},
Comm. Math. Phys. \textbf{55} (1977), 149--162.

\bibitem{Tang03}
M. Tang,
\emph{Uniqueness of positive radial solutions for $\Delta u-u+u^p=0$ on an annulus},
J. Differential Equations \textbf{189} (2003), no. 1, 148--160.
 

\bibitem{Tang}
M. Tang,
\emph{Uniqueness of bound states to $\Delta u-u+|u|^{p-1}u=0$ in $\R^n$, $n\ge3$},
Invent. Math. \textbf{243} (2026), 245--291.
 

\bibitem{Weinstein83}
M. I. Weinstein,
\emph{Nonlinear Schr\"odinger equations and sharp interpolation estimates},
Comm. Math. Phys. \textbf{87} (1983), 567--576.
 

\bibitem{Weinstein85}
M. I. Weinstein,
\emph{Modulational stability of ground states of nonlinear Schr\"odinger equations},
SIAM J. Math. Anal. \textbf{16} (1985), 472--491.
 

\bibitem{Yanagida91}
E. Yanagida,
\emph{Uniqueness of positive radial solutions of $\Delta u+g(r)u+h(r)u^p=0$ in $\R^n$},
Arch. Rational Mech. Anal. \textbf{115} (1991), no. 3, 257--274.
 

\bibitem{YZZ}
K. Yang, C. Zeng and X. Zhang,
\emph{The uniqueness of the ground state and the dynamics of nonlinear Schr\"odinger equation with inverse square potential},
SIAM J. Math. Anal. \textbf{58} (2026), no. 4, 4077--4131.
 

%\bibitem{YZ26}
%K. Yang and X. Zhou,
%\emph{Uniqueness of bound states for 
%		$\Delta u-|u|^{q-1}u+|u|^{p-1}u= 0$ in $\mathbb{R}^n$, $n\ge 3$}, Preprint.

\bibitem{YZ26}
K. Yang and X. Zhou,
\emph{Uniqueness of bound states for a class of elliptic equations with double-power nonlinearities}, Preprint.



\bibitem{ZZ}
C. Zhang and X. Zhang,
\emph{Uniqueness of bound states for sublinear elliptic equations},
arXiv:2606.17840v2 (2026).





\end{thebibliography}
\end{document}